\documentclass[10pt,letterpaper]{article}
\usepackage[utf8]{inputenc}
\usepackage[T1]{fontenc}
\usepackage{amsmath}
\usepackage{amsfonts}
\usepackage{amssymb}
\usepackage{amsthm}
\usepackage{bbm}
\usepackage{graphicx}
\usepackage{hyperref}
\usepackage{float}
\usepackage{caption}
\usepackage{subcaption}
\usepackage{amssymb}
\usepackage{mathrsfs}

\newcommand{\eq}{:=}

\newcommand{\grad}{\boldsymbol \nabla}
\renewcommand{\div}{\grad \cdot}

\newcommand{\jmp}[1]{\,[\![#1]\!]}
\newcommand{\avg}[1]{\{\!\!\{#1\}\!\!\}}

\newcommand{\BF}{\boldsymbol F}

\newcommand{\bn}{\boldsymbol n}

\newcommand{\btau}{\boldsymbol \tau}

\newcommand{\CB}{\mathcal B}
\newcommand{\CC}{\mathcal C}

\newcommand{\CF}{\mathcal F}

\newcommand{\CI}{\mathcal I}
\newcommand{\CJ}{\mathcal J}

\newcommand{\CO}{\mathcal O}
\newcommand{\CP}{\mathcal P}

\newcommand{\CT}{\mathcal T}

\usepackage[letterpaper, total={6in, 8in}]{geometry}
\usepackage{enumerate}

\newtheorem{theorem}{Theorem}[section]
\newtheorem{lemma}[theorem]{Lemma}
\newtheorem{definition}[theorem]{Definition}
\newtheorem{corollary}[theorem]{Corollary}
\newtheorem{assumption}[theorem]{Assumption}
\newtheorem{hypothesis}[theorem]{Hypothesis}
\newtheorem{remark}[theorem]{Remark}
\newtheorem{proposition}[theorem]{Proposition}

\newtheorem{example}[theorem]{Example}

\usepackage{todonotes}
\usepackage{xcolor}

\usepackage{cleveref}

\DeclareMathOperator{\spn}{span}

\usepackage{empheq}

\DeclareMathOperator*{\argmin}{arg\,min}
\usepackage{authblk}

\usepackage{titlesec}

\titleformat{\paragraph}
{\normalfont\normalsize\bfseries}{\theparagraph}{1em}{}
\titlespacing*{\paragraph}
{0pt}{3.25ex plus 1ex minus .2ex}{1.5ex plus .2ex}

\title{Source regularization through projection in dual norms for nonconforming finite element discretizations}
\author[1]{Ignacio Muga}
\author[2]{Sergio Rojas}
\author[3]{Kristoffer G. van der Zee}
\author[4,5]{Patrick Vega}
\affil[1]{Institute of Mathematics, Pontificia Universidad Cat\'olica de Valpara\'{\i}so, Valpara\'iso, Chile
\texttt{ignacio.muga@pucv.cl}}
\affil[2]{School of Mathematics, Monash University, Melbourne, Australia \protect\\ \texttt{sergio.rojas@monash.edu}}
\affil[3]{School of Mathematical Sciences, University of Nottingham, Nottingham, UK\protect\\ \texttt{KG.vanderZee@nottingham.ac.uk}}
\affil[4]{Department of Mathematics and Computer Science,\protect\\ Universidad de Santiago de Chile, Santiago, Chile\protect\\ \texttt{patrick.vega@usach.cl}}
\affil[5]{Computational Heat and Fluid Flow Laboratory,\protect\\ Universidad de Santiago de Chile, Santiago, Chile}

\usepackage{tikz}

\usepackage{pstricks}
\usepackage{color}

\usepackage{eso-pic}

\usepackage{tikz}
\usetikzlibrary{shapes,shapes.geometric, arrows, shapes.symbols}

\tikzset
{database/.style={
		cylinder,
		shape border rotate=90,
		aspect=0.25,
		minimum width=3cm, minimum height=1cm, text centered, draw=black, fill=gray!30
	}
} 

\tikzstyle{startstop} = [ellipse, minimum width=3cm, minimum height=1cm,text centered, draw=black, fill=red!30]
\tikzstyle{io} = [trapezium, trapezium left angle=70, trapezium right angle=110, minimum width=3cm, minimum height=1cm, text centered, draw=black, fill=blue!30]
\tikzstyle{process} = [rectangle, minimum width=3cm, minimum height=1cm, text centered, draw=black, fill=orange!30]
\tikzstyle{decision} = [diamond, minimum width=3cm, minimum height=1cm, text centered, draw=black, fill=green!30]
\tikzstyle{doc} = [tape,tape bend top=none,minimum width=3cm, minimum height=1cm, text centered, draw=black, fill=yellow!30]
\tikzstyle{arrow} = [thick,->,>=stealth]

\begin{document}
\maketitle

\begin{abstract}
\noindent
We propose and analyze a dual-norm projection methodology for regularizing rough linear functionals within nonconforming finite element discretizations of partial differential equations in reflexive, strictly convex Banach spaces. To overcome the intractability of computing exact projections in negative spaces and the potential lack of well-defined action of singular sources on nonconforming discrete test spaces, we introduce linear smoothing (averaging) operators and formulate the regularization as an inexact residual-minimization problem on an extended sum space. Under a discrete Fortin compatibility condition between the piecewise-polynomial trial space and the nonconforming test space, we establish well-posedness, quasi-optimal a priori error bounds, and a posteriori error estimates, based on the discrete residual representative computed together with the regularized source, that separate the source-regularization error from the PDE discretization error. We construct explicit nonconforming Fortin operators and verify the theoretical assumptions across several model problems, including a two-dimensional Poisson equation on an L-shaped domain with a Dirac delta source discretized via Crouzeix–Raviart and symmetric interior penalty discontinuous Galerkin methods, a one-dimensional problem with the derivative of a Dirac delta, and a two-dimensional anisotropic electrostatic problem driven by a dipole source.
\end{abstract}



\setcounter{tocdepth}{3}
\tableofcontents

\section{Introduction}

Problems involving partial differential equations (PDEs) with irregular (or rough) source terms arise from different contexts in science and engineering. Among others, we can mention the reconstruction of arterial pressure from imaged blood-flow data via the so-called pressure Poisson equation \cite{sani_shen_pironneau_gresho_2006,song_leahy_boyd_brundage_napel_1994}; inverse problems in electroencephalography formulated as electrostatics problems with a dipole source \cite{alonsorodriguez_camano_rodriguez_valli_2014,valli_2012}; and beam bending problems under singular loading conditions such as concentrated forces or moments~\cite{yavari_sarkani_moyer_2000}. 

From a numerical standpoint, finite element approximations of problems with Dirac sources have been analyzed through a priori~\cite{apel_benedix_sirch_vexler_2011,bertoluzza_decoene_lacouture_martin_2018,casas_1985,dangelo_2012,eriksson_1985,koppl_wohlmuth_2014,scott_1973} and a posteriori~\cite{agnelli_2014,allendes_otarola_salgado_2019,araya_behrens_rodriguez_2006,gaspoz_morin_veeser_2017} error estimates, also for discontinuous Galerkin methods~\cite{houston_wihler_2012} and for line sources~\cite{dangelo_quarteroni_2008,gjerde_kumar_nordbotten_wohlmuth_2019,li_wan_yin_zhao_2021}. 
While many of these  papers focus on Dirac or line sources, more irregular functionals such as dipoles or concentrated moments 
present challenges in their treatment.

The more irregular the functionals acting as sources, the more regular the spaces on which they have to act, which makes it necessary to use variational formulations with high-order test spaces. If we opt for conforming discretizations of such test spaces, then piecewise polynomial function spaces with  global smoothness are needed. Even though such conforming approximations can be constructed, nonconforming discretizations avoid the need to build globally smooth finite element spaces with the regularity required by the rough functional; see~\cite{MR807009} for a review of nonconforming methods.

To fix ideas, let us consider the following abstract linear PDE (in variational form) over a Lipschitz domain $\Omega\subset\mathbb R^d$:
\begin{equation}\label{eq:model}
	\begin{cases}
		\text{Find }u\in U\text{, such that}\\
		b(u,v)=\langle f,v\rangle_{V^*,V},\qquad\forall v\in V,
	\end{cases}
\end{equation}
where $ U $ and $ V $ are (trial and test) Banach spaces, $ V^* $ is the dual space of $ V $, $ b(\cdot,\cdot) $ is a bounded bilinear form, $ f\in V^* $ is an irregular source (e.g., $ f\notin L^1(\Omega)$) and $ \langle\cdot,\cdot\rangle_{V^*,V} $ denotes the duality
pairing between $V^*$ and $V$. We further assume $\inf$-$\sup$ stability, namely, the existence of a constant $\gamma_b>0$ such that:
\begin{equation}\label{eq:infsup}
\|b(w,\cdot)\|_{V^*}:=\sup_{v\in V}{b(w,v)\over \|v\|_V}\geq \gamma_b \|w\|_U,\qquad\forall w\in U.
\end{equation} 
In addition, we assume surjectivity in the sense that every $f\in V^*$ has a solution $u\in U$ to problem~\eqref{eq:model}, which is unique by~\eqref{eq:infsup}.

We are interested in irregular functionals~$v \mapsto \langle f,v\rangle_{V^*,V}$ acting on regular test functions $v:\Omega\to\mathbb{R}, $ such as:
\begin{enumerate}[i.]
\item Singular actions over derivatives\footnote{Here, $ D^2v $ denotes the Hessian matrix of $ v $.}:
	\begin{equation*}
		 v\longmapsto\int_{\Omega}\BF\cdot\grad v\qquad\text{ or }\qquad v\longmapsto\int_{\Omega}\mathbb{F}:D^2 v,
	\end{equation*}
 where $\BF:\Omega\to\mathbb R^d$ and $\mathbb{F}:\Omega\to\mathbb R^d\times\mathbb R^d$ are functions that may have singular behavior in $\Omega$.
\item Point sources defined by a Dirac delta $\delta_{x_0}$ distribution (or its derivatives):
$$
v\longmapsto v(x_0)\qquad\text{ or }\qquad v\longmapsto\boldsymbol\beta\cdot\grad v(x_0),
$$
  for a given $x_0\in\Omega\subset\mathbb{R}^d$ and a fixed vector $\boldsymbol\beta\in\mathbb{R}^d$; or a higher-order derivative, e.g. for a 1-D domain,\footnote{Here, the superscript $n\in\mathbb{N}\cup\{0\} $ denotes the $n$-th derivative.}
  $$
  v\longmapsto\delta_{x_0}^{(n)}(v):=(-1)^n v^{(n)}(x_0),
  $$
  with a given $x_0\in\Omega\subset\mathbb{R}$.
\item Line sources with density $\psi$ (or vector density $\boldsymbol{\varphi}$):
$$
    v\longmapsto\int_C\psi\, v\qquad\text{ or }\qquad v\longmapsto\int_C\boldsymbol{\varphi}\cdot\grad v,
$$
for a given contour $C\subset\overline{\Omega}\subset\mathbb R^d$.
\end{enumerate}

Regularizations are commonly used to  avoid complications when directly dealing with irregular functionals; see e.g.~\cite{hosseini_nigam_stockie_2016,millar_muga_rojas_vanderzee_2021} for a discussion on issues related to convergence rates, 
and implementability using software packages. 
In this work, we consider piecewise-polynomial regularizations~$f_H \in L^\infty(\Omega)$ of the irregular functional~$f\in V^*$.\footnote{Nonpolynomial regularized approximations of the Dirac delta can be found in~\cite{hosseini_nigam_stockie_2016,tornberg_engquist_2004}.}

    To avoid overloading the notation, the functional    \begin{equation}\label{eq:action}
V\ni v\longmapsto \int_\Omega f_H v
\end{equation}
associated with $f_H\in L^\infty(\Omega)$ will also be denoted as $f_H\in V^*$.

Thus, for a given~$f_H$, the regularized problem associated to~\eqref{eq:model} is:
\begin{equation}\label{eq:model_regular}
	\begin{cases}
		\text{Find }u^H\in U\text{, such that}\\
		b(u^H,v)=\displaystyle\int_\Omega f_H v,\quad\forall v\in V.
	\end{cases}
\end{equation}

When $V$ is a higher-order Sobolev space\footnote{This is the case for higher-order PDEs and for highly irregular right-hand side functionals.}, e.g., $V=H^2(\Omega)$, a conforming finite element discretization of~\eqref{eq:model_regular} requires $C^1$-continuous elements, such as the Argyris element, which may be impractical to implement. We therefore consider nonconforming discretizations of~\eqref{eq:model_regular}.

We refer to a nonconforming approximation setting whenever $ U_h\not\subset U $ and/or $ V_h\not\subset V $; typically, $ U_h $ and $ V_h $ are piecewise polynomial spaces with lower global continuity. The discrete problem of interest is: 
\begin{equation}\label{eq:model_discrete}
	\begin{cases}
		\text{Find }u_h\in U_h\text{, such that}\\
		b_h(u_h,v_h)=\displaystyle\int_\Omega f_H v_h,\quad\forall v_h\in V_h,
	\end{cases}
\end{equation}
for an appropriate discrete bilinear form $b_h(\cdot,\cdot)$ associated with the particular nonconforming setting, such that, as $h\to 0$, the solution $u_h$ of~\eqref{eq:model_discrete} converges to the solution~$u^H$ of~\eqref{eq:model_regular}.

The objective of this paper is to propose  and analyze, in the general setting of reflexive, strictly convex Banach spaces, a \emph{quasi-optimal} projection methodology in~$V^*$,
which, for a given~$f\in V^*$, constructs a \emph{near-best} regularization~$f_H$ 
in a  piecewise-polynomial space~$G_H\subset L^\infty(\Omega)$. 

We focus on projections that operate within \emph{nonconforming} discrete test spaces, of the same type as those used in~\eqref{eq:model_discrete}.

We adopt the regularize-then-discretize approach, which naturally leads to the following two-part error bound (cf.~\cite[Eq.~(2)]{hosseini_nigam_stockie_2016}):
\begin{equation}\label{eq:triangle}
\|u-u_h\|_{U(h)} \leq \underbrace{\|u-u^H\|_{U(h)}}_{\hbox{\small\it regularization error}} + \underbrace{\|u^H-u_h\|_{U(h)}}_{\hbox{\small\it discretization error}},
\end{equation}
where $U(h):=U+U_h$ is a suitable extended sum space, endowed with an appropriate norm. 

The \emph{discretization error} may be treated using standard nonconforming finite element analysis; see e.g.,~\cite[Section~2.3]{ern2013theory}.\footnote{Controlling the error~$u^H-u_h$ with adaptive nonconforming finite element methods benefits from a piecewise-polynomial~$f_H$, since quadrature errors and data oscillation may then vanish.} The \emph{regularization error} is controlled by $ \| f-f_H\|_{V^*}$ (see proof of Theorem~\ref{thm:error1}). Therefore, a near-best regularization~$f_H$ yields quasi-optimal a~priori error bounds based on~\eqref{eq:triangle}, while an adaptive construction of~$f_H$ allows us to control the regularization error up to a prescribed tolerance.

The main contribution of this work is the analysis of an inexact projector in dual spaces within abstract nonconforming settings. To explain the challenges involved, note first that the best-approximation projector $P:V^*\to G_H$ in the dual (negative) space~$V^*$ is intractable, because the dual norm involves a supremum over the \emph{infinite}-dimensional space~$V$: 
$$
  P(f) = \arg\!\!\!\!\min_{g_H \in G_H} \left\| f- g_H \right\|_{V^*}
  = \arg\!\!\!\!\min_{g_H \in G_H} \sup_{v\in V} \frac{ \left< f- g_H ,v\right>_{V^*,V}}{\|v\|_V}\,.
$$

Instead, our construction is \emph{inexact} in the sense that it considers a projector $P_{H}: V^* \rightarrow G_H$ using a \emph{discrete} dual norm based on a discrete test space~$V_H$. For example, in the \emph{conforming} case (i.e., when~$V_H\subset V$) such a projector, which we denote by $P^H$, is defined by:
$$
  P^{H} (f) 
  = \arg\!\!\!\!\min_{g_H \in G_H} \sup_{v_H\in V_H} \frac{ \left< f- g_H ,v_H\right>_{V^*,V}}{\|v_H\|_V}\,.
$$

Inexact projections are related to residual-minimization methods in discrete dual Banach
norms, which were studied in~\cite{MugZee_SINUM2020} in conforming settings. 
Our current work is a continuation of our previous work~\cite{millar_muga_rojas_vanderzee_2021}, which focused on quasi-optimal source projections within \emph{conforming} settings.

To extend to nonconforming settings $V_H \not\subset V$, we use a suitable abstract smoothing (averaging) operator $\mathcal{O}_H: V_H \rightarrow V$ and subsequently formulate the inexact projection as a discrete residual-minimization problem on an extended sum space $V(H) := V + V_H$. 

In this case, $P_H$ is defined by (cf.~\eqref{eq:mixed_discrete_nonconf2} and~\eqref{eq:discrete_min_nonconf}):
\begin{equation}\label{eq:inex_nonconf}
  P_{H} (f) 
  = \arg\!\!\!\!\min_{g_H \in G_H} \sup_{v_H\in V_H} \frac{ \big< f, \mathcal{O}_H (v_H)\big>_{V^*,V}-\displaystyle\int_\Omega g_Hv_H}{\|v_H\|_{V_H}}\,.
\end{equation}
Notice that this definition reduces to $P^H$ when $V_H\subset V$ and $\CO_H$ is the identity.
 
The main result of our work is that this inexact projection~\eqref{eq:inex_nonconf} is stable and quasi-optimal provided a suitable Fortin compatibility condition holds for the involved discrete spaces~$G_H$ and $V_H$.

As part of the analysis, we show how to extend a Fortin operator to the sum space $V(H)$, and we construct Fortin operators for a Crouzeix--Raviart pair and for the graph-space pairs used in the applications.

The remainder of this paper is organized as follows. Section 2 introduces the preliminary theoretical framework, establishing a two-part error bound separating regularization and discretization errors, along with Banach-space duality maps and the Fortin compatibility condition. Section 3 reviews the conforming source-projection approach and derives overall a priori and a posteriori error estimates when combined with nonconforming PDE discretizations. Section 4 develops the nonconforming projection method by introducing smoothing (averaging) operators on extended sum spaces, proving well-posedness, quasi-optimality, and a posteriori bounds. Section 5 defines discrete settings used throughout the work: finite element spaces, jump/average operators, bubble functions, etc. Section 6 presents numerical applications demonstrating the methodology on an L-shaped Poisson problem with a Dirac delta source (using Crouzeix–Raviart and SIP-DG discretizations), a one-dimensional problem with the derivative of a Dirac delta, and a two-dimensional anisotropic electrostatic problem with a dipole source. Section 7 summarizes the main findings and conclusions. Finally, Appendix A constructs the extended sum-space norm and verifies the stability, Fortin, and averaging assumptions for each discrete pair analyzed in the numerical experiments.

\section{Preliminaries}
This section begins with a result that relates the {\it regularization error} in~\eqref{eq:triangle} with the error made by the regularized source $f_H$, revealing the importance of having good control over it (see Theorem~\ref{thm:error1}). 
Next, we introduce two theoretical concepts that are necessary to keep in mind in order to delve into the theory we are going to present. The first corresponds to the duality map of a Banach space, which is a kind of extension of the Riesz map associated with Hilbert spaces. The second concept is the Fortin condition, which allows us to transfer the stability of the residual in the full dual-norm to the discrete dual-norm.

\begin{remark}
From now on, whenever we use the $\lesssim$ symbol, it will denote {\it less than or equal to}, except for a mesh-independent multiplicative constant.
\end{remark}

\subsection{Error analysis for regularized nonconforming setting}

The result in this section can be of independent interest.
We start working with the following assumption.
\begin{assumption}\label{ass:trial_bound}
Let $U$ be the trial space of~\eqref{eq:model} and $U_h\not\subset U$ be the nonconforming discrete approximation space used in~\eqref{eq:model_discrete}.  We assume the existence of a common sum space $U(h):=U+U_h$ endowed with a norm $\|\cdot\|_{U(h)}$ such that
\begin{equation}\label{eq:trial_bound}
    \|w\|_{U(h)} \lesssim \|w\|_U, \quad \forall w\in U,
\end{equation}
where the underlying constant in~\eqref{eq:trial_bound} is mesh-independent (i.e., $h$-independent).
\end{assumption}

Under this assumption, the regularization error can be bounded by the error of the regularized source, measured in the norm of $V^*$, as the following result shows.

\begin{theorem}\label{thm:error1}
    Let $u\in U$ be the solution of the continuous problem~\eqref{eq:model}, let $u^H\in U$ be the solution of the regularized problem~\eqref{eq:model_regular}, and let $u_h\in U_h$ be the discrete solution of the nonconforming problem~\eqref{eq:model_discrete}. Under Assumption~\ref{ass:trial_bound} we have the following error estimate:
    \begin{equation}
        \|u-u_h\|_{U(h)} \lesssim {1\over\gamma_b}\|f-f_H\|_{V^*} + \|u^H-u_h\|_{U(h)},
    \end{equation}
where $\gamma_b>0$ denotes the $\inf$-$\sup$ constant in~\eqref{eq:infsup}.
\end{theorem}
\begin{proof}
Combining the triangle inequality with~\eqref{eq:trial_bound}, we have:
\begin{alignat}{2}
   \|u-u_h\|_{U(h)} & \leq \|u-u^H\|_{U(h)} + \|u^H-u_h\|_{U(h)} \tag{by triangle inequality}\\
   & \lesssim \|u-u^H\|_{U} + \|u^H-u_h\|_{U(h)} \tag{by Assumption~\ref{ass:trial_bound}}\\
   & \leq {1\over\gamma_b}\|b(u,\cdot)-b(u^H,\cdot)\|_{V^*}+ \|u^H-u_h\|_{U(h)}
   \tag{by $\inf$-$\sup$ stability~\eqref{eq:infsup}}\\
   & = {1\over\gamma_b}\|f-f_H\|_{V^*} + \|u^H-u_h\|_{U(h)}. \tag{by~\eqref{eq:model} and~\eqref{eq:model_regular}}
\end{alignat}
\end{proof}

\subsection{Duality maps}

In general, the duality map of a Banach space is set-valued. We need it to be single-valued, since it appears as an operator in the mixed formulations below, and this holds under a geometric property of the norm. We first recall this property, smoothness, together with strict convexity, which will also be needed below. 

A Banach space $X$ is \emph{strictly convex} if $\|x\|_X=\|y\|_X=1$ and $x\neq y$ imply $\|\tfrac12(x+y)\|_X<1$; equivalently, $\|x\|_X=\|y\|_X=\|\tfrac12(x+y)\|_X$ implies $x=y$ \cite[Ch.~II, Definition~1.1]{cioranescu_1990}. A Banach space $X$ is \emph{smooth} if every $x\neq0$ has a unique norming functional, i.e., a unique $x^*\in X^*$ with $\|x^*\|_{X^*}=1$ and $\langle x^*,x\rangle_{X^*,X}=\|x\|_X$ \cite[Ch.~I, Definition~3.1]{cioranescu_1990}. Both are properties of the norm with which $X$ is endowed.

The space $X$ is smooth if and only if its norm is G\^ateaux differentiable on $X\setminus\{0\}$ \cite[Ch.~I, Theorem~3.5]{cioranescu_1990}. Moreover, the two notions are dual to each other: if $X^*$ is strictly convex, then $X$ is smooth, and if $X^*$ is smooth, then $X$ is strictly convex \cite[Ch.~II, Theorem~1.3]{cioranescu_1990}; in particular, a reflexive $X$ is smooth if and only if $X^*$ is strictly convex. Thus, if $X^*$ is strictly convex, every $x\neq0$ has a unique norming functional, which gives the uniqueness in the following definition. Let us recall the definition of the single-valued duality map from~\cite[Definition~3]{millar_muga_rojas_vanderzee_2021} (see also~\cite{cioranescu_1990}):

\begin{definition}[Duality Map]\label{def:duality_map}
    Let $X$ be a Banach space and assume that its dual space $ X^* $ is strictly convex. For $ s>1 $, the single-valued duality map $ \CJ_{s,X}:X\to X^* $ is the unique operator satisfying, for all $x\in X$:
    \begin{enumerate}[i.]
        \item $ \langle\CJ_{s,X}(x),x\rangle_{X^*,X}=\|\CJ_{s,X}(x)\|_{X^*}\|x\|_X. $
        \item $ \|\CJ_{s,X}(x)\|_{X^*}=\|x\|_X^{s-1} $.
    \end{enumerate}
\end{definition}

Notice that if $X$ is a Hilbert space endowed with inner product $(\cdot,\cdot)_X$, then $\CJ_{2,X}(x)=(x,\cdot)_X$, i.e., $\CJ_{2,X}$ coincides with the standard Riesz isometry of $X$. For more details and properties of the duality map we refer to~\cite{brezis,cioranescu_1990}.

\begin{remark}\label{rem:dualitymap}
If not necessary, and to ease the notation, we drop the subscript $s$ and just write 
$\CJ_X:=\CJ_{s,X}$.
\end{remark}

\begin{example}\label{ex:dmap}
For $X=W_0^{1,q}(\Omega)$ endowed with the norm $\|\cdot\|_{W_0^{1,q}}^q:=\displaystyle\sum_{i=1}^d\int_\Omega \left|{\partial(\cdot)\over\partial x_i}\right|^q$ we take $s=q$ and consider the duality map defined by:
$$
\left<\CJ_{W_0^{1,q}}(r),v\right>_{W^{-1,p},W_0^{1,q}}:=\sum_{i=1}^d\int_\Omega \left|{\partial r\over\partial x_i}\right|^{q-2}{\partial r\over\partial x_i}{\partial v\over\partial x_i}\,,\qquad \forall r,v\in W_0^{1,q}(\Omega).
$$
\end{example}

\subsection{The Fortin condition}
As previously mentioned, the Fortin condition allows us to transfer stability from continuous problems to discrete problems. Discrete trial and test spaces that satisfy this condition are called {\it compatible pairs}. Examples of such compatibility are presented in subsequent sections. Abstractly speaking, we establish the Fortin condition as the following assumption.

\begin{assumption}\label{ass:Fortin}
Consider a conforming finite-dimensional (trial) space $G_H\subset V^*\cap L^\infty(\Omega)$ discretizing $V^*$ and a (conforming or nonconforming) finite-dimensional (test) space $V_H$ discretizing $V$. Consider a norm $\|\cdot\|_{V(H)}$ in the extended sum space $V(H):=V+V_H$, with $V(H)\equiv V$ if $V_H\subset V$. We assume that, for the discrete pairing $(G_H,V_H)$, there exists a linear and continuous (Fortin) operator $\Pi:V\to V_H$ such that:
\begin{align}
    & \|\Pi v\|_{V(H)} \leq C_\Pi \|v\|_{V(H)}, \quad \forall v\in V \text{ and some $H$-independent constant } C_\Pi >0;\label{Fortin1}\\
    & \displaystyle\int_\Omega g_H(v-\Pi v)=0, \quad \forall g_H\in G_H \text{ and } \forall v\in V.\label{Fortin2}
\end{align}
Assume, in addition, that the Fortin operator reproduces the
conforming part of the discrete test space, namely,
$$
\Pi w_H=w_H,
\qquad
\forall w_H\in V\cap V_H.
$$
\end{assumption}

\section{The conforming projection approach}\label{sec:conforming}

Although the discrete test space $V_h$ in~\eqref{eq:model_discrete} is nonconforming, we can use a conforming discrete test space $V_H\subset V$ to compute a regularization $f_H$, as we did in our previous work~\cite{millar_muga_rojas_vanderzee_2021}. 

Let $\CJ_{V}:V\to V^*$ be the duality map of $V$ (see Definition~\ref{def:duality_map} and Remark~\ref{rem:dualitymap}). Given a conforming discrete trial space $G_H\subset V^*\cap L^\infty(\Omega)$, the conforming projection approach aims to compute $r_H\in V_H$ and $f_H\in G_H$ such that:
\begin{equation}\label{eq:mixed_discrete_conf}
\left\{
\begin{array}{rll}
\Big<\CJ_{V}(r_H),v_H\Big>_{V^*,V} + \displaystyle\int_\Omega f_H\,v_H& = \Big<f,v_H\Big>_{V^*,V}\,, & \forall v_H\in V_H,\\\\
\displaystyle\int_\Omega g_H\,r_H & =0\,, & \forall g_H\in G_H.
\end{array}
\right.
\end{equation}

\begin{remark}As can be inferred from~\cite[Theorem~4.1]{MugZee_SINUM2020}, the mixed method~\eqref{eq:mixed_discrete_conf} corresponds to the saddle point formulation of the 
discrete residual minimization
\begin{equation}\label{eq:discrete_min}
f_H=\argmin_{g_H\in G_H}\|f-g_H\|_{{V_H}^*}\,.
\end{equation}
\end{remark}

The following Theorem establishes the well-posedness of~\eqref{eq:mixed_discrete_conf} as well as its main approximation properties (cf.~\cite[Theorems 6 \& 7]{millar_muga_rojas_vanderzee_2021}). 
\begin{theorem}\label{thm:wellposedness_conf}
    Let $V$ and $V^*$ be strictly convex and reflexive Banach spaces. Assume that the finite-dimensional approximation subspaces $G_H\subset V^*$ and $V_H\subset V$ satisfy the Fortin Assumption~\ref{ass:Fortin}. Then, for any $f\in V^*$, there is a unique $(r_H,f_H)\in V_H\times G_H$ solution of problem~\eqref{eq:mixed_discrete_conf}. The solution satisfies the a priori estimates:
\begin{equation}\label{eq:apriori}
\|r_H\|_V^{s-1} \leq \|f\|_{V^*} \qquad \hbox{ and }\qquad \|f_H\|_{V^*}\leq 2C_\Pi \|f\|_{V^*}. 
\end{equation}
Moreover, we have the quasi-optimality properties:
\begin{equation}\label{eq:quasi-optimal}
\|r_H\|_V^{s-1}\leq \inf_{g_H\in G_H}\|f-g_H\|_{V^*} \qquad\hbox{ and }\qquad 
\|f-f_H\|_{V^*}\leq (1+2C_\Pi)\inf_{g_H\in G_H}\|f-g_H\|_{V^*}.
\end{equation}
Furthermore, we have the a posteriori error estimates:
\begin{equation}\label{eq:aposteriori}
    \|r_H\|_V^{s-1}\leq \|f-f_H\|_{V^*} \leq \operatorname{osc}(f) + C_\Pi\|r_H\|_V^{s-1}\,, 
\end{equation}
where the oscillation term is defined by
$$
\operatorname{osc}(f):=\sup_{v\in V}{\langle f,v-\Pi v\rangle_{V^*,V}\over \|v\|_V}.
$$
\end{theorem}

\begin{proof}

See the proof in~\cite[Theorems 6 \& 7]{millar_muga_rojas_vanderzee_2021}. 

\end{proof}

\begin{remark}We refer to our previous work~\cite[Section~4]{millar_muga_rojas_vanderzee_2021} for compatible pairs satisfying the conforming projection approach.
\end{remark}

Combining Theorems~\ref{thm:error1} and~\ref{thm:wellposedness_conf},
we obtain the following overall error estimates.

\begin{corollary}[Overall error estimates]
\label{cor:overall_error}

Let the assumptions of Theorems~\ref{thm:error1}
and~\ref{thm:wellposedness_conf} hold. Then,
\begin{equation}
    \|u-u_h\|_{U(h)}
    \lesssim
    \frac{1+2C_\Pi}{\gamma_b}
    \inf_{g_H\in G_H}\|f-g_H\|_{V^*}
    + \|u^H-u_h\|_{U(h)}.
    \label{eq:overall_apriori}
\end{equation}
Alternatively, we have
\begin{equation}
    \|u-u_h\|_{U(h)}
    \lesssim
    \frac{1}{\gamma_b}
    \Big(
        \operatorname{osc}(f)
        + C_\Pi\|r_H\|_V^{s-1}
    \Big)
    + \|u^H-u_h\|_{U(h)}.
    \label{eq:overall_aposteriori}
\end{equation}
\end{corollary}

\begin{remark}
Estimates~\eqref{eq:overall_apriori}
and~\eqref{eq:overall_aposteriori} provide, respectively,
a priori and a posteriori control of the regularization
contribution to the overall error. The second term on
the right-hand side of both estimates can be further bounded
in terms of the best approximation of $u^H$ in $U_h$ and
the consistency error of the nonconforming discretization
by means of Strang's second lemma
(see \cite[Lemma~27.15]{ern_guermond_2021b}),
provided its assumptions are satisfied.
\end{remark}

\section{The nonconforming projection approach}\label{sec:nonconforming}
In many situations, conforming test spaces are difficult to construct or are beyond our computing capabilities. Thus, in this section, we analyze a projection method (alternative to~\eqref{eq:mixed_discrete_conf}) where the discrete test space $V_H$ is nonconforming (i.e., $V_H\not\subset V$) and has its own norm $\|\cdot\|_{V_H}$. 

As usual, we define the extended sum space $V(H):=V+V_H$ and work under the following assumption.
\begin{assumption}\label{ass:extended_norm}
    In the extended space $V(H):=V+V_H$, there is an extended norm $\|\cdot\|_{V(H)}$ such that 
    (cf.~\cite[\S 2.2]{ern2013theory}):
    \begin{alignat}{2}
       \|v\|_{V(H)}\lesssim & \,\|v\|_V, && \quad \forall v\in V;\label{eq:Vbound}\\
       \|v_H\|_{V(H)} = & \,\|v_H\|_{V_H}, && \quad \forall v_H\in V_H.\label{eq:cong}
     \end{alignat}  
     
Moreover, we assume that for any $z\in V(H)$, there is a (stable) decomposition $z=v+v_H$, with $v\in V$ and $v_H\in V_H$, such that:
\begin{equation}\label{eq:decomposition}
\|v\|_{V(H)}\lesssim \|z\|_{V(H)}\qquad\hbox{and}\qquad \|v_H\|_{V(H)}\lesssim \|z\|_{V(H)}\,.
\end{equation}
\end{assumption}

\begin{remark}\label{rem:stable_decomp}
    From~\cite[Theorem~2.10]{brezis}, we know that, if $V(H)$ is a Banach space in which $V$ is closed, any $z\in V(H)$ admits a stable decomposition that satisfies~\eqref{eq:decomposition}. The tricky question is whether the constants in the inequalities~\eqref{eq:decomposition} are independent of the discretization parameter $H$. Below we construct a norm for which they are (see Proposition~\ref{prop:sum-norm-assumption}).
\end{remark}

\begin{remark}\label{rem:inverse_ineq}
 If $V(H)$ is a Banach space and Assumption~\ref{ass:extended_norm} holds, then the reverse inequality of~\eqref{eq:Vbound} also holds, with a constant that may depend on $H$. Indeed, using a stable decomposition $z=v+v_H$, the map $z\mapsto [v_H]$, from $V(H)$ to the quotient space $V_H/(V\cap V_H)$, is well defined and bounded since (by~\eqref{eq:cong} and~\eqref{eq:decomposition}):
 $$
 \|[v_H]\|:=\inf_{w_H\in V_H\cap V}\|v_H+w_H\|_{V_H}
 \leq \|v_H\|_{V_H}=\|v_H\|_{V(H)}\lesssim \|z\|_{V(H)}. 
 $$
 Notice that the kernel of this map is $V$, which implies that $V$ is closed in $V(H)$. Thus, by~\eqref{eq:Vbound}, the identity from $(V,\|\cdot\|_V)$ onto $(V,\|\cdot\|_{V(H)})$ is a bounded bijection between Banach spaces. Therefore, by the open mapping Theorem, its inverse is also bounded.
\end{remark}

Designing a nonconforming projection method for a rough functional $f\in V^*$ is nontrivial. The first problem we need to face is the case when $\langle f,v_H\rangle_{V^*,V}$ is not well-defined for all $v_H\in V_H$.
The customary remedy for this drawback is to work with a smoothing (averaging) bounded linear operator 
$\CO_H:V_H\to V$, such as the Oswald interpolation operator in the context of diffusive PDEs (see \cite[\S 22.2]{ern_guermond_2021a}). We further make the following assumption on these operators.

\begin{assumption}\label{ass:extended}
The smoothing linear operators $\CO_H:V_H\to V$ we work with satisfy:
    $$
    \CO_H v_H= v_H,\qquad\forall v_H\in V_H\cap V.
    $$
\end{assumption}

\begin{remark}\label{rem:adjoint} Assumption~\ref{ass:extended} implies that $\CO_H$ can be extended to a linear operator $\CO_H:V(H)\to V$ in such a way that $\CO_H v=v$ for all $v\in V$. Indeed, define such an extension as:
    \begin{align}\nonumber
        \CO_H(v+v_H)\eq v+\CO_H v_H, \qquad \forall\, v\in V,\ \forall\, v_H\in V_H.
    \end{align}
    Notice that this is a well-defined extension. 
    
    If $v+v_H=\widetilde v+\widetilde v_H$, then $w_H\eq v-\widetilde v=\widetilde v_H-v_H\in V\cap V_H$, and 
    $$
\CO_H(v+v_H)-\CO_H(\widetilde v+\widetilde v_H)
= \big(v+\CO_Hv_H\big)-\big(\widetilde v+\CO_H\widetilde v_H\big)=w_H-\CO_Hw_H=0.
    $$
Conversely, since $V_H\cap V\subset V$, Assumption~\ref{ass:extended} is also necessary for such an extension to exist. Moreover, if $V(H)$ is a Banach space and Assumption~\ref{ass:extended_norm} holds, then the extension is bounded. Indeed, given $z\in V(H)$ and a stable decomposition $z=v+v_H$, we have:
    $$
    \|\CO_Hz\|_V\le\|v\|_V+\|\CO_H\|\,\|v_H\|_{V_H}\le C_H\|v\|_{V(H)}+\|\CO_H\|\,\|v_H\|_{V(H)}\lesssim\big(C_H+\|\CO_H\|\big)\|z\|_{V(H)},
    $$
    for some constant $C_H>0$ (see Remark~\ref{rem:inverse_ineq}).
    In that case, the adjoint of the extended operator $\CO_H$ (i.e., ${\CO_H}^*:V^*\to {V(H)}^*$) is also bounded and satisfies:
    $$
    \left<{\CO_H}^*\circ f,v\right>_{{V(H)}^*,V(H)}=\left<f,\CO_Hv\right>_{V^*,V}=
    \left<f,v\right>_{V^*,V}, \qquad \forall f\in V^* \quad\hbox{and}\quad\forall v\in V.
    $$
\end{remark}

\begin{remark}\label{rem:example_HHO}
    A notable example of operators satisfying Assumption~\ref{ass:extended} is the one introduced in \cite{veeser_zanotti_2019} (see also \cite{ern_zanotti_2020} for an application to HHO methods). In \cite{veeser_zanotti_2019}, the authors consider a bubble smoother $B_H:V_H\to V$ and a nodal averaging operator $A_H:V_H\to V_H\cap V$, which is the identity on $V_H\cap V$, to define the stabilized bubble smoother $E_H:V_H\to V$ given by
    \begin{align}
        E_H v_H\eq A_H v_H+B_H(v_H-A_H v_H), \qquad \forall\, v_H\in V_H.
    \end{align}
      Hence, $E_H$ satisfies Assumption~\ref{ass:extended}, since $E_Hv_H=v_H+B_H(0)=v_H$ for all $v_H\in V_H\cap V$. 
\end{remark}

Under the previous assumptions, we introduce the nonconforming projection approach. Let $\CJ_{V_H}:V_H\to {V_H}^*$ be the duality map of the Banach space $V_H$ (see Definition~\ref{def:duality_map} together with Remark~\ref{rem:dualitymap}). Given a conforming discrete trial space $G_H\subset L^\infty(\Omega)$, we want to analyze the following projection method that aims to compute $r_H\in V_H$ and $f_H\in G_H$ such that:
\begin{equation}\label{eq:mixed_discrete_nonconf2}
\left\{
\begin{array}{rll}
\Big<\CJ_{V_H}(r_H),v_H\Big>_{{V_H}^*,V_H} + \displaystyle\int_\Omega f_H\,v_H & = \Big< f,\CO_Hv_H\Big>_{{V}^*,V}\;, & \quad\forall v_H\in V_H,\\\\
\displaystyle\int_\Omega g_H\,r_H & =0\,, & \quad\forall g_H\in G_H.
\end{array}
\right.
\end{equation}

\begin{remark}
Again, as can be inferred from~\cite[Theorem~4.1]{MugZee_SINUM2020}, the mixed method~\eqref{eq:mixed_discrete_nonconf2} corresponds to the saddle point formulation of the 
discrete residual minimization (with ${\CO_H}^*\circ f$ restricted to $V_H$)
\begin{equation}\label{eq:discrete_min_nonconf}
f_H=\argmin_{g_H\in G_H}\|{\CO_H}^*\circ f-g_H\|_{{V_H}^*}\,.
\end{equation}
\end{remark}

We will soon verify that well-posedness and main properties of~\eqref{eq:mixed_discrete_nonconf2} are guaranteed provided a suitable Fortin operator exists (see Assumption~\ref{ass:Fortin}). Nevertheless, the solution $f_H$ of~\eqref{eq:mixed_discrete_nonconf2} at best will approximate ${\CO_H}^*\circ f$ in some dual norm (cf.~\eqref{eq:discrete_min_nonconf}). 
In order to control the distance between $f_H$ and $f$ in the $V^*$ norm (as required to apply Theorem~\ref{thm:error1}), we need
the following result:   

\begin{lemma}\label{lem:error_control}
   Given any $f\in V^*$ and $g_H\in G_H\subset L^\infty(\Omega)$, we have 
   $$
   \|f-g_H\|_{V^*} \lesssim \|{\CO_H}^*\circ f - g_H\|_{{V(H)}^*}\,\,.
   $$
   In particular, this estimate holds for $g_H = f_H$, the solution of~\eqref{eq:mixed_discrete_nonconf2} and~\eqref{eq:discrete_min_nonconf}.
\end{lemma}

\begin{proof}
By definition of the dual norm, we have
\begin{alignat}{2}
    \|f-g_H\|_{V^*} & = \sup_{v\in V}{\left< f-g_H,v\right>_{V^*,V}\over \|v\|_V}\notag\\
     & = \sup_{v\in V}{\left<{\CO_H}^*\circ f-g_H,v\right>_{{V(H)}^*,V(H)}\over \|v\|_V}
     \tag{by Remark~\ref{rem:adjoint}}\\
     & \lesssim \sup_{v\in V}{\left<{\CO_H}^*\circ f-g_H,v\right>_{{V(H)}^*,V(H)}\over \|v\|_{V(H)}}
     \tag{by~\eqref{eq:Vbound}}\\
     & \leq \sup_{z\in V(H)}{\left<{\CO_H}^*\circ f-g_H,z\right>_{{V(H)}^*,V(H)}\over \|z\|_{V(H)}}
     \tag{since $V\subset V(H)$}\\
     & = \|{\CO_H}^*\circ f - g_H\|_{{V(H)}^*}\,\,\notag.
\end{alignat}
\end{proof}

In view of Lemma~\ref{lem:error_control}, the question now is whether the solution $f_H$ of the discrete method~\eqref{eq:mixed_discrete_nonconf2} reduces the error $\|{\CO_H}^*\circ f - f_H\|_{{V(H)}^*}$. The answer is found in the following result.

\begin{theorem}\label{thm:projection1}
    Let $V(H)$ and ${V(H)}^*$ be strictly convex and reflexive Banach spaces. Assume that the finite-dimensional approximation subspaces $V_H\not\subset V$ and $G_H\subset L^\infty(\Omega)$ satisfy the Fortin Assumption~\ref{ass:Fortin}. Then, for any $f\in V^*$, there is a unique $(r_H,f_H)\in V_H\times G_H$ solution of problem~\eqref{eq:mixed_discrete_nonconf2}. The solution satisfies the a priori estimates:
\begin{equation}\label{eq:apriori_nonconf}
\|r_H\|_{V_H}^{s-1} \lesssim \|{\CO_H}^*\circ f\|_{{V(H)}^*} \qquad \hbox{ and }\qquad \|f_H\|_{{V(H)}^*}\lesssim \|{\CO_H}^*\circ f\|_{{V(H)}^*}\,. 
\end{equation}
Moreover, we have the quasi-optimality properties:
\begin{equation}\label{eq:quasi-optimal_nonconf}
\begin{array}{rl}
\|r_H\|_{V_H}^{s-1}\lesssim & \displaystyle\inf_{g_H\in G_H}\|{\CO_H}^*\circ f-g_H\|_{{V(H)}^*}\,\,;\\\\ 
\|{\CO_H}^*\circ f-f_H\|_{{V(H)}^*}\lesssim & \displaystyle\inf_{g_H\in G_H}\|{\CO_H}^*\circ f-g_H\|_{{V(H)}^*}\,\,.
\end{array}
\end{equation}
Furthermore, we have the a posteriori error estimates:
\begin{equation}\label{eq:aposteriori_nonconf}
\|r_H\|_{V_H}^{s-1}\lesssim \|{\CO_H}^*\circ f-f_H\|_{{V(H)}^*} \lesssim \operatorname{osc}({\CO_H}^*\circ f) + \|r_H\|_{V_H}^{s-1}\,, 
\end{equation}
where the oscillation term is defined by
$$
\operatorname{osc}({\CO_H}^*\circ f):=\sup_{v\in V}{\langle f,v-\CO_H(\Pi v) \rangle_{V^*,V}\over \|v\|_{V(H)}}.
$$
\end{theorem}

\begin{proof}

By~\eqref{eq:cong}, the norms of $V(H)$ and $V_H$ coincide on $V_H$. Moreover, $V(H)$ is smooth, because $V(H)^*$ is strictly convex~\cite[Ch.~II, Theorem~1.3~ii)]{cioranescu_1990}, and so is $V_H$, whose norm is the restriction of that of $V(H)$. Since the duality map of a smooth space is the G\^ateaux derivative of $\frac1s\|\cdot\|^s$ (Asplund's theorem; see~\cite[Ch.~I, Theorem 4.4]{cioranescu_1990}), and since, for $r_H,v_H\in V_H$, the function $t\mapsto\frac1s\|r_H+tv_H\|^s$ is the same in $V(H)$ and in $V_H$, differentiating it at $t=0$ gives $\langle\CJ_{s,V_H}(r_H),v_H\rangle_{V_H^*,V_H}=\langle\CJ_{s,V(H)}(r_H),v_H\rangle_{V(H)^*,V(H)}$ for all $r_H,v_H\in V_H$. Thus, \eqref{eq:mixed_discrete_nonconf2} is equivalent to:
\begin{equation}\label{eq:mixed_discrete_nonconf}
\left\{
\begin{array}{rll}
\Big<\CJ_{V(H)}(r_H),v_H\Big>_{{V(H)}^*,V(H)} + \displaystyle\int_\Omega f_H\,v_H & = \Big< f,\CO_H(v_H)\Big>_{{V}^*,V}\,, & \quad\forall v_H\in V_H,\\\\
\displaystyle\int_\Omega g_H\,r_H & =0\,, & \quad\forall g_H\in G_H.
\end{array}
\right.
\end{equation}
Therefore, we work with the latter formulation~\eqref{eq:mixed_discrete_nonconf}, which can be seen as a conforming projection in $V(H)^*$ (since $V_H\subset V(H)$). As a result, properties~\eqref{eq:apriori_nonconf}--\eqref{eq:aposteriori_nonconf} will be direct consequences of~\cite[Theorems 6 \& 7]{millar_muga_rojas_vanderzee_2021}, provided a Fortin operator from $V(H)$ onto $V_H$ exists, which we demonstrate below to conclude the proof. 

Using the Fortin Assumption~\ref{ass:Fortin}, let us define an extended operator $\widetilde\Pi:V(H)\to V_H$ such that $\widetilde\Pi(v+v_H):=\Pi v+v_H$, for all $v\in V$ and $v_H\in V_H$. 
This extended operator is well-defined. Indeed, if
$v+v_H=\widetilde v+\widetilde v_H$, then
$$
w_H:=v-\widetilde v=\widetilde v_H-v_H\in V\cap V_H,
$$
and using linearity and reproduction properties of $\Pi$, we obtain
$$
\Pi v+v_H-\big(\Pi\widetilde v+\widetilde v_H\big)
=
\Pi w_H-w_H=0.
$$
Let us prove that $\widetilde\Pi$ satisfies the standard assumptions of a Fortin operator. 
Indeed,~\eqref{Fortin2} implies
$$
\int_\Omega g_H \left(v+v_H -\widetilde\Pi(v+v_H)\right)=\int_\Omega g_H (v-\Pi v)=0, \quad\forall g_H\in G_H \quad\hbox{and} \quad\forall\, (v+v_H)\in V(H). 
$$
Finally, given $z\in V(H)$, let $z=v+v_H$ be a stable decomposition as in~\eqref{eq:decomposition}. Then:
\begin{alignat}{2}
\|\widetilde\Pi z\|_{V(H)} \leq & \,\|\Pi v\|_{V(H)} + \|v_H\|_{V(H)}\tag{by triangle inequality}\\
\leq &\,  C_\Pi\|v\|_{V(H)} + \|v_H\|_{V(H)}\tag{by~\eqref{Fortin1}}\\
\lesssim &\,  (C_\Pi +1)\|z\|_{V(H)}\,.\tag{by~\eqref{eq:decomposition}}
\end{alignat}
\end{proof}

\begin{remark}
Theorem~\ref{thm:projection1} requires an extended norm satisfying Assumption~\ref{ass:extended_norm} such that $V(H)$ and $V(H)^*$ are strictly convex and reflexive Banach spaces. Such a norm is not readily available. In the applications of Section~\ref{sec:applications}, the norm of $V_H$ is a broken norm, given by a formula that also makes sense on $V(H)$. Endowing $V(H)$ with this formula, when it defines a norm there, gives~\eqref{eq:cong}, but proving the stable decomposition~\eqref{eq:decomposition} for it, with constants independent of $H$, requires problem-dependent arguments (cf. Remark~\ref{rem:stable_decomp}). In Appendix~\ref{sec:norms}, we complement such a formula with a term that provides~\eqref{eq:decomposition}, obtaining a norm that meets all the requirements of Theorem~\ref{thm:projection1}, under a hypothesis involving only the norms of $V$ and $V_H$, which can be checked directly in each application (see Hypothesis~\ref{ass:norms}).
\end{remark}

\section{Discrete spaces}\label{sec:discrete-spaces}
Given a domain $\Omega\subset\mathbb R^d$, let us consider a family of conforming triangulations $\{\CT_H\}_{H>0}$ partitioning $\Omega$ into nonoverlapping simplices $K$ verifying the shape-regularity condition\footnote{i.e., there exists a positive constant $\kappa$ such that $h_K/\rho_K\leq\kappa$ for all $K\in\CT_H$ and for all $H>0$, where $h_K$ and $\rho_K$ denote the diameter of $K$ and the radius of the largest ball inscribed in $K$, respectively.}.

Let $G_H\eq\spn\{\mathbbm{1}_K\}_{K\in\CT_H}\subset {V(H)}^*$, where for each $K\in\CT_H$, $\mathbbm{1}_K$ corresponds to the action 
$$z\mapsto \int_K z\,, \qquad \forall z\in V(H).$$
This is the space that will be used to project rough functionals throughout the paper.

Consider the space $\CP_1(\CT_H)$ of piecewise linear polynomials subordinated to a mesh $\CT_H$ and define the spaces:
$$
\begin{array}{l}
\mathbb P_1(\CT_H):=\{v_H\in\CP_1(\CT_H): v_H \hbox{ is globally continuous}\};\\\\
\mathring{\mathbb P}_1(\CT_H):=\{v_H\in\mathbb{P}_1(\CT_H) : v_H|_{\partial\Omega}=0\}.
\end{array}
$$

For every interior facet $F=K^+\cap K^-$, we fix once and for all a
unit normal vector $\bn_F$ pointing from $K^+$ to $K^-$. For a
piecewise smooth scalar function $v$ and vector field $\btau$, we set
\[
\jmp{v}_F
:=
v|_{K^+}-v|_{K^-},
\quad
\avg{v}_F
:=
\frac12
\left(
v|_{K^+}+v|_{K^-}
\right) \quad \hbox{ and }\quad
\avg{\btau}_F
:=
\frac12
\left(
\btau|_{K^+}+\btau|_{K^-}
\right).
\]
While, for a boundary facet $F\subset\partial\Omega$, we take
$\bn_F=\bn$ (the outward unit normal) and set
\[
\jmp{v}_F=\avg{v}_F:=v|_F
\quad\hbox{ and }\quad
\avg{\btau}_F:=\btau|_F.
\]

We denote by $\CF_H^i$ and $\CF_H^\partial$
the sets of interior and boundary facets of $\CT_H$,
respectively, and set
$$
\CF_H
:=
\CF_H^i\cup\CF_H^\partial.
$$
For $K\in\CT_H$, we denote by $\mathcal F_K$ the set of facets of $K$, and set $\mathcal F_K^i:=\mathcal F_K\cap\mathcal F_H^i$ and $\mathcal F_K^\partial:=\mathcal F_K\cap\mathcal F_H^\partial$.
Let
$$
\mathcal{CR}(\mathcal T_H)
:=
\left\{
v_H\in\CP_1(\CT_H):
\int_F\jmp{v_H}_F\,ds=0,
\quad
\forall F\in\mathcal F_H
\right\}
$$
be the standard lowest-order Crouzeix--Raviart space over
$\mathcal T_H$ with vanishing boundary condition.

On the other hand, consider the interior local bubble functions $b_K\in W_0^{1,q}(K)$ defined by:
\begin{align}
    b_K(x)=\prod_{j=1}^{d+1}\lambda^K_j(x),\qquad K\in \CT_H,
\end{align}
where the set $\{\lambda^K_j\}_{j=1}^{d+1}$ denotes the barycentric coordinates of $K$.
The space generated by these bubble functions will be:
\begin{align}
    \CB(\CT_H)\eq\left\{v\in W_0^{1,q}(\Omega):v|_{K}\in{\rm span}\{b_K\},\,\forall K\in\CT_H\right\}.
\end{align}

\begin{example}[Smoothing/averaging operator $\CO_H$]
Given a discrete nonconforming test space $V_H$, let $\{x_i\}\subset\overline{\Omega}$ be the nodes of its $\mathcal C^0(\overline{\Omega})$ counterpart, i.e., $V_H\cap \CC^0(\overline{\Omega})$. Let $\{\phi_i\}$ denote the set of the associated nodal basis functions.\footnote{For instance, if $V_H=\mathcal{CR}(\CT_H)+\mathcal B(\CT_H)$, then the set of nodes are the vertices and the barycenters of the elements.}
Let $\omega_i:=\{K\in\CT_H:x_i\in\overline K\}$ be the set of elements sharing the node $x_i$.
For $v_H\in V_H$, consider the following smoothing/averaging operator:
\begin{equation}\label{eq:Oswald}
\CO_Hv_H:=\sum_{i}\alpha_i(v_H)\,\phi_i,
\qquad\text{where}\quad
\alpha_i(v_H):=\displaystyle\frac{1}{\#\omega_i}\sum_{K\in\omega_i}\big(v_H|_K\big)(x_i). 
\end{equation}
By construction, $\CO_H$ is linear and $\CO_Hv_H$ belongs to $V_H\cap W^{1,q}(\Omega)$.
Moreover, for $V= W^{1,q}(\Omega)$, notice that $\CO_H$ is the identity on $V_H\cap V$
and thus satisfies Assumption~\ref{ass:extended}. 

If homogeneous Dirichlet boundary conditions need to be imposed, as for $V=W_0^{1,q}(\Omega)$ in Section~\ref{sec:CR}, it is enough to set $\alpha_i(v_H)=0$, $\forall x_i\in\partial\Omega$; then $\CO_Hv_H\in V_H\cap W_0^{1,q}(\Omega)$, and $\CO_H$ is still the identity on $V_H\cap W_0^{1,q}(\Omega)$ (see Proposition~\ref{prop:Oswald-CR}).
\end{example}

\section{Applications}\label{sec:applications}
\subsection{Elliptic PDE with projected Dirac delta source on L-shaped domain}

We start by considering projections of the Dirac delta distribution. For $d \geq 2$, this distribution does not belong to $H^{-1}(\Omega)$. Hence, we work with standard (unweighted) Sobolev spaces of integer order, where the Dirac delta is well defined as a bounded linear functional (e.g., $W^{1,q}(\Omega)$ with $q>d$).

Motivated by \cite{agnelli_2014,araya_behrens_rodriguez_2006}, we consider an L-shaped domain $\Omega\subset\mathbb{R}^2$ defined by the vertices $(0, 0)$, $(0,-1)$, $(1,-1)$, $(1, 1)$, $(-1, 1)$,
and $(-1, 0)$. We take the Poisson problem
\begin{align}\label{eq:lshape-problem}
\left\{
    \begin{aligned}
    -\Delta u &= \delta_{x_0} && \text{in } \Omega, \\
    u         &= g            && \text{on } \partial\Omega,
    \end{aligned}
\right.
\end{align}
where $x_0=\left({1\over2},{1\over2}\right)\in\Omega$ and \( g \) is chosen so that the exact solution is
\begin{align}
    u(x)=-\frac{1}{2\pi}\ln|x-x_0|+|x|^\frac{2}{3}\sin\left(\frac{2}{3}(\pi-\arg(x))\right),\qquad \arg(x)\in(-\pi,\pi].
\end{align}

We project the Dirac delta onto piecewise polynomial spaces using the conforming and nonconforming approaches of Sections~\ref{sec:conforming} and~\ref{sec:nonconforming}, respectively. 

For the conforming approach, we take $V_H=\left(\mathring{\mathbb P}_1(\CT_H)+\CB(\CT_H)\right)\subset W_0^{1,q}(\Omega)$ and make use of the $G_H/V_H$ compatible pair, which already satisfies the Fortin Assumption~\ref{ass:Fortin} (see~\cite[Section~4.1]{millar_muga_rojas_vanderzee_2021}). We adaptively compute $(r_H,f_H)\in V_H\times G_H$ such that
\begin{equation}
\left\{
\begin{array}{rll}
\Big<\CJ_{W_0^{1,q}}(r_H),v_H\Big>_{W^{-1,p},W_0^{1,q}} + \displaystyle\int_\Omega f_H\,v_H & = v_H(x_0), & \quad\forall v_H\in V_H,\\\\
\displaystyle\int_\Omega g_H\,r_H & =0\,, & \quad\forall g_H\in G_H,
\end{array}
\right.
\end{equation}
where $\CJ_{W_0^{1,q}}$ is defined in Example~\ref{ex:dmap}. The adaptive process uses $\|r_H\|_{W_0^{1,q}}^{q-1}$ and its local counterparts as error indicators (see~\cite[Algorithm~1]{millar_muga_rojas_vanderzee_2021}).

On the other hand, for the nonconforming approach, we take 
$$
V_H=(\mathcal{CR}(\CT_H)+\CB(\CT_H))\not\subset W_0^{1,q}(\Omega)=:V,
$$ 
endowed with the following norm and duality map\footnote{Endowing $V(H)$ with the norm~\eqref{eq:sum-norm}, Assumptions~\ref{ass:Fortin}, \ref{ass:extended_norm} and~\ref{ass:extended} hold; see Section~\ref{app:CR}.}: 
\begin{equation}\label{eq:VHnorm}
\begin{array}{rll}
\|v_H\|_{V_H}^q:= & \displaystyle\sum_{K\in\CT_H}\sum_{i=1}^2
\int_K|\partial_iv_H|^q, & \forall v_H\in V_H;\\
\left<\CJ_{V_H}(r_H),v_H\right>_{{V_H}^*,V_H}:= & 
\displaystyle\sum_{K\in\CT_H}\sum_{i=1}^2\int_K\left|\partial_i r_H\right|^{q-2}\partial_ir_H\,\partial_i v_H, & \forall r_H,v_H\in V_H.
\end{array}
\end{equation}
We adaptively compute $(r_H,f_H)\in V_H\times G_H$ satisfying~\eqref{eq:mixed_discrete_nonconf2}, where in this case, the operator $\CO_H$ is defined in~\eqref{eq:Oswald}, after setting homogeneous boundary data.

\subsubsection{Nonconforming Crouzeix--Raviart elements}
\label{sec:CR}

We first consider Crouzeix--Raviart elements for the approximation of problem~\eqref{eq:lshape-problem}. The source $\delta_{x_0}$ is regularized using either the conforming pair
$G_H/\big(\mathring{\mathbb P}_1(\CT_H)+\mathcal B(\mathcal T_H)\big)
$
or the nonconforming pair
$
G_H/\big(\mathcal{CR}(\CT_H)+\mathcal B(\mathcal T_H)\big).
$
In both cases, once we obtain the projected source $f_H\in G_H$, we solve the regularized problem adaptively using lowest-order Crouzeix--Raviart elements. 

Starting from the source-projection mesh $\mathcal T_H$, we denote by $\mathcal T_h$ the mesh generated by the subsequent adaptive PDE refinement, and define $\mathcal{CR}(\mathcal T_h)$, $\mathcal F_h^i$, $\mathcal F_h^\partial$,
$\mathcal F_h$, and, for $K\in\mathcal T_h$, $\mathcal F_K^i$ and $\mathcal F_K^\partial$, analogously to the corresponding sets on $\mathcal T_H$
(see Section~\ref{sec:discrete-spaces}), with the homogeneous boundary condition in $\mathcal{CR}(\mathcal T_h)$ replaced by the Dirichlet datum $g$.

The error will be measured in the extended norm:
$$
\|\cdot\|_{W^{1,p}(\mathcal T_h)}:=\left(\sum_{K\in\mathcal T_h}\|\cdot\|_{W^{1,p}(K)}^p\right)^{1\over p},
$$
which already satisfies Assumption~\ref{ass:trial_bound} for $U=W^{1,p}(\Omega)$ and 
$U_h=\mathcal{CR}(\mathcal T_h)$.

We take $p=1.2$ (hence $q=6$), which is the limiting Sobolev exponent for this domain, because of the reentrant corner, \eqref{eq:infsup} holds only for $p>1.2$. In this case, Theorem~\ref{thm:error1} does not formally apply, although the observed behavior is the expected one. We drive the PDE-mesh refinement using a standard residual-type a posteriori error indicator written in the $L^p$ setting, i.e., with the usual element and facet residuals measured
in $L^p$ and scaled accordingly; see
\cite[Section~6]{verfurth_1994_mcom} and~\cite{dari_duran_padra_vampa_1996}. More precisely, 
our global indicator is
$
\eta_h
:=
\left(
\sum_{K\in\mathcal T_h}\eta_K^p
\right)^{1/p},
$
where the local indicators are given by:
\begin{equation}\label{eq:Laplace_indicators}
\begin{aligned}
\eta_K^p
={}&
h_K^p
\|f_H+\Delta_h u_h\|_{L^p(K)}^p
+
\frac12
\sum_{F\in\mathcal F_K^i}
h_F
\left\|
\jmp{\nabla_h u_h\cdot\bn_F}_F
\right\|_{L^p(F)}^p
\\
&+
\frac12
\sum_{F\in\mathcal F_K^i}
h_F^{1-p}
\left\|
\jmp{u_h}_F
\right\|_{L^p(F)}^p
+
\sum_{F\in\mathcal F_K^\partial}
h_F^{1-p}
\|u_h-g\|_{L^p(F)}^p .
\end{aligned}
\end{equation}

\begin{figure}[t]
    \centering
    \begin{subfigure}[t]{0.48\textwidth}
        \centering
        \includegraphics[width=\textwidth]
        {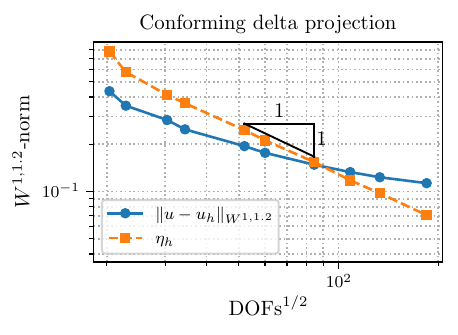}
        \caption{Conforming projection.}
    \end{subfigure}
    \hfill
    \begin{subfigure}[t]{0.48\textwidth}
        \centering
        \includegraphics[width=\textwidth]
        {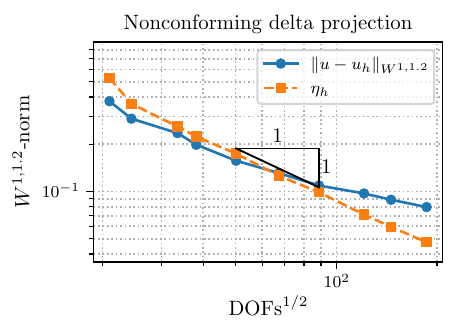}
        \caption{Nonconforming projection.}
    \end{subfigure}
    \caption{Crouzeix--Raviart approximation of the L-shaped problem
    using the conforming and nonconforming projections of the Dirac delta.
    The source projection is stopped after six adaptive refinements.
    The two panels use the same vertical scale.}
    \label{fig:exp1A}
\end{figure}

To illustrate the effect of source-regularization accuracy, we first stop the adaptive projection after six refinements. Figure~\ref{fig:exp1A} compares the conforming and nonconforming projections. In both cases, the PDE indicator initially follows the error and decreases with the expected first-order rate. As the PDE mesh is further refined, the error $\|u-u_h\|_{W^{1,p}(\mathcal T_h)}$ starts to flatten, while $\eta_h$ continues to decrease. At this stage, the contribution associated with source regularization is no longer negligible relative to the PDE discretization error.

\begin{figure}[t]
    \centering
    \begin{subfigure}[t]{0.48\textwidth}
        \centering
        \includegraphics[width=\textwidth]
        {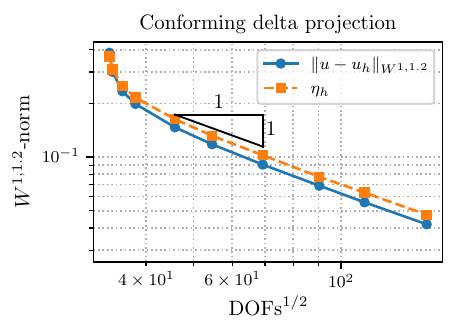}
        \caption{Conforming projection.}
    \end{subfigure}
    \hfill
    \begin{subfigure}[t]{0.48\textwidth}
        \centering
        \includegraphics[width=\textwidth]
        {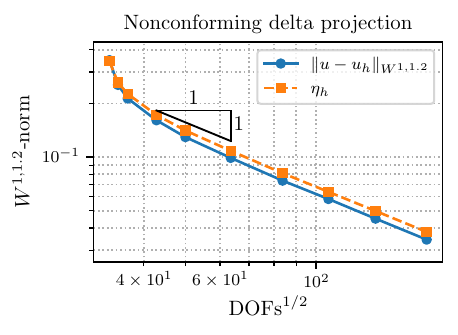}
        \caption{Nonconforming projection.}
    \end{subfigure}
    \caption{Crouzeix--Raviart approximation of the L-shaped problem
    using the conforming and nonconforming projections of the Dirac delta.
    The source projection is stopped after fourteen adaptive refinements.
    The two panels use the same vertical scale.}
    \label{fig:exp1B}
\end{figure}

We then increase the number of adaptive source-projection refinements to fourteen. Figure~\ref{fig:exp1B} shows the corresponding results. The source regularization error is now sufficiently small over the range of PDE meshes considered, and both $\|u-u_h\|_{W^{1,p}(\mathcal T_h)}$ and $\eta_h$ exhibit the expected order-one convergence. The conforming and nonconforming projections behave comparably.

\subsubsection{Discontinuous Galerkin elements}
\label{sec:DG}

We now solve problem~\eqref{eq:lshape-problem} using a symmetric
interior penalty discontinuous Galerkin (SIP-DG) method. We use the
same conforming and nonconforming source regularizations as in Section~\ref{sec:CR}. In both cases, we perform fourteen adaptive source-projection refinements before solving the regularized PDE.

As in Section~\ref{sec:CR}, the broken norm $\|\cdot\|_{W^{1,p}(\CT_h)}$ satisfies Assumption~\ref{ass:trial_bound} for the space $U_h:=\CP_1(\CT_h)$ used below, since it coincides with $\|\cdot\|_{W^{1,p}(\Omega)}$ on $U=W^{1,p}(\Omega)$.

Given a regularized source $f_H\in G_H$, the SIP-DG approximation $u_h\in U_h$ is defined by (see, e.g., \cite{arnold2002unified,ern2013theory}):
$$
b_h(u_h,v_h)=\ell_h(v_h),
\qquad
\forall v_h\in U_h,
$$
where
\begin{align*}
b_h(w_h,v_h)
={}&
\sum_{K\in\mathcal T_h}
\int_K \nabla w_h\cdot\nabla v_h
-
\sum_{F\in\mathcal F_h}
\int_F
\avg{\nabla w_h}_F\cdot\bn_F\,
\jmp{v_h}_F
\\
&
-
\sum_{F\in\mathcal F_h}
\int_F
\avg{\nabla v_h}_F\cdot\bn_F\,
\jmp{w_h}_F
+
\sum_{F\in\mathcal F_h}
\frac{\gamma}{h_F}
\int_F
\jmp{w_h}_F\,\jmp{v_h}_F,
\end{align*}
and
$$
\ell_h(v_h)
=
\int_\Omega f_Hv_h
-
\sum_{F\in\mathcal F_h^\partial}
\int_F g\,\nabla v_h\cdot\bn_F
+
\sum_{F\in\mathcal F_h^\partial}
\frac{\gamma}{h_F}
\int_F gv_h .
$$
We take $\gamma=20$. For the adaptive PDE solve, we use the same $L^p$-scaled residual indicator $\eta_K$ (see~\eqref{eq:Laplace_indicators}) and global indicator $\eta_h$ introduced in Section~\ref{sec:CR}. The same residual structure, consisting of the element residual, normal-flux jumps, solution jumps, and the boundary
residual, is standard for SIP-DG discretizations; see, e.g.,
\cite{KarPa:03}. 

\begin{figure}[t]
    \centering
    \begin{subfigure}[t]{0.48\textwidth}
        \centering
        \includegraphics[width=\textwidth]
        {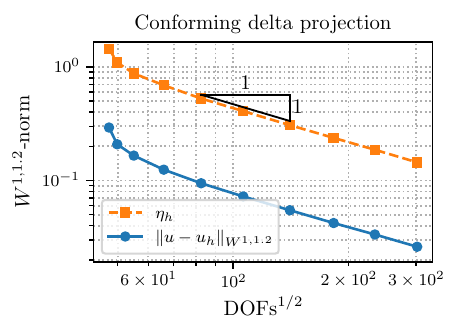}
        \caption{Conforming projection.}
    \end{subfigure}
    \hfill
    \begin{subfigure}[t]{0.48\textwidth}
        \centering
        \includegraphics[width=\textwidth]
        {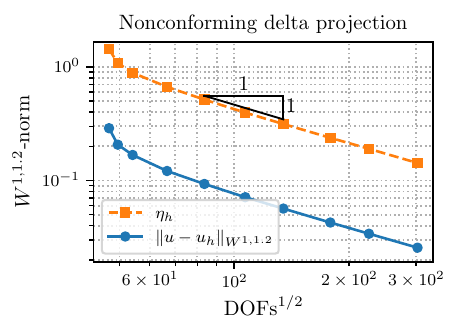}
        \caption{Nonconforming projection.}
    \end{subfigure}
    \caption{Adaptive SIP-DG approximation of the L-shaped problem using
    the conforming and nonconforming projections of the Dirac delta.
    Fourteen adaptive source-projection refinements are performed before
    solving the regularized PDE. The two panels use the same vertical scale.}
    \label{fig:exp2}
\end{figure}

Figure~\ref{fig:exp2} compares the results obtained with the conforming and
nonconforming projections. In both cases, the error
$\|u-u_h\|_{W^{1,p}(\mathcal T_h)}$ in the extended norm (with $p=1.2$)
and the indicator $\eta_h$ decrease with the expected order-one rate. The two source regularizations produce comparable behavior for the subsequent SIP-DG approximation.

\subsection{Projection of the derivative of a Dirac delta}\label{sec:diracdeltaderivative}

In this subsection, we address the projection of rougher source terms, in particular functionals defined by the action of derivatives of the Dirac delta. We use the same notation and assumptions for the family of triangulations $\{\CT_H\}_{H>0}$ and consider one- and two-dimensional settings.

The underlying differential model problem will be the following:
\begin{align}\label{eq:rough_PDE}
\left\{
    \begin{aligned}
    -\operatorname{div}(\sigma\nabla u)     &= -\operatorname{div}(\boldsymbol\beta\delta_{x_0}) &&\text{in } \Omega, \\
    (\sigma\nabla u)\cdot\bn   & = 0           &&  \text{on } \partial\Omega,\\
    \int_\Omega u         &= 0,            
    \end{aligned}
\right.
\end{align}
where $x_0\in\Omega$, $\boldsymbol\beta\in \mathbb R^d$ and $\sigma\in [L^\infty(\Omega)]^{d\times d}$ is a positive definite matrix function, such that $-\operatorname{div}\big(\sigma\nabla(\cdot)\big)$ is an elliptic operator.
The trial and test spaces for the variational formulation of this problem are:
\begin{align}\label{eq:trial-test}
    \begin{aligned}
    U:= & \left\{w\in L^p(\Omega): \int_\Omega w =0\right\};\\
    V:= & \left\{v\in W^{1,q}(\Omega): \operatorname{div}(\sigma^T\nabla v)\in L^q(\Omega) \wedge (\sigma^T\nabla v)\cdot\bn=0\right\},
    \end{aligned}
\end{align}
where the above condition $(\sigma^T\nabla v)\cdot\bn=0$ must be understood weakly as:
$$
\int_\Omega w\operatorname{div}(\sigma^T\nabla v) + \nabla w\cdot(\sigma^T\nabla v)=0, \quad\forall w\in W^{1,p}(\Omega).
$$

We endow $V$ with the graph norm $\|v\|_V^q:=\|v\|_{q,\Omega}^q+\|\nabla v\|_{q,\Omega}^q+\|\operatorname{div}(\sigma^T\nabla v)\|_{q,\Omega}^q$. If $q>d$ and $V$ is continuously embedded in $W^{2,q}(\Omega)$, then $V\subset C^1(\overline\Omega)$ and the functional $f=-\operatorname{div}(\boldsymbol\beta\delta_{x_0})$ is in $V^*$. Indeed,
$$
\left<f,v\right>_{V^*,V}=(\boldsymbol\beta\cdot\nabla v)(x_0),
$$
which is linear and satisfies $|\langle f,v\rangle_{V^*,V}|\le|\boldsymbol\beta|\,\|\nabla v\|_{L^\infty(\Omega)}\lesssim\|v\|_{W^{2,q}(\Omega)}\lesssim\|v\|_V$. This embedding does not follow from the definition of $V$ for a general $\sigma\in[L^\infty(\Omega)]^{d\times d}$ (e.g., for a discontinuous $\sigma$, $\nabla v$ may jump across interfaces, and $(\boldsymbol\beta\cdot\nabla v)(x_0)$ need not be defined). Nevertheless, the embedding holds in the two settings considered below: in Section~\ref{sec:one-dim}, where $d=1$, $\sigma=1$ and $V\subset W^{2,q}(0,1)$ by definition; and in Section~\ref{sec:dipole}, where $\sigma$ is constant and diagonal and $\Omega$ is a rectangle (see~\eqref{eq:reg-2d}).

The variational formulation of problem~\eqref{eq:rough_PDE} reads:
$$
\left\{
\begin{array}{l}
\text{Find $u\in U$ such that}\\
\displaystyle-\int_\Omega u\operatorname{div}(\sigma^T\nabla v)
= (\boldsymbol\beta\cdot\nabla v)(x_0),\quad\forall v\in V.
\end{array}
\right.
$$
Since constants belong to $V$ and make the left-hand side vanish, this problem is solvable only if $\langle f,1\rangle_{V^*,V}=0$, which holds for $f=-\operatorname{div}(\boldsymbol\beta\delta_{x_0})$; this suffices for Theorem~\ref{thm:error1}, whose proof only uses~\eqref{eq:infsup} and the existence of $u$ and $u^H$. However, given a piecewise polynomial regularization $f_H\in G_H$ of $f$ (such that $\int_\Omega f_H=0$, for compatibility with the Neumann problem), we aim to solve the regularized nonconforming discrete problem:
\begin{equation}\label{eq:Neumann}
\left\{
\begin{array}{l}
\text{Find $u_h\in\mathbb P_1(\mathcal T_h)$ and $\lambda\in\mathbb R$ such that}\\
\displaystyle\int_\Omega (\sigma\nabla u_h)\cdot\nabla v_h+\lambda
\int_\Omega v_h
= \int_\Omega f_H v_h,\quad\forall v_h\in\mathbb P_1(\mathcal T_h),\\\\
\displaystyle\int_\Omega u_h=0.
\end{array}
\right.
\end{equation}

Notice that~\eqref{eq:Neumann} computes on a discrete trial space conforming to $U$, but on a discrete test space nonconforming to $V$. 

\subsubsection{One-dimensional case}\label{sec:one-dim}

For $x_0:={1\over2}\in\Omega:=(0,1)$, we use the derivative of a Dirac delta $f=-\delta'_{x_0}$ as a source term. Consider the associated one-dimensional elliptic problem:
\begin{align}\label{eq:one-d-problem}
\left\{
    \begin{aligned}
    -u''     &= -\delta'_{x_0} \quad\text{in } \Omega, \\
    u'(0) &=u'(1)       = 0, \\
    \int_0^1 u         &= 0,
    \end{aligned}
    \right.
\end{align}
whose exact solution is $u(x)=\mathcal H\left(x-{1\over2}\right)-{1\over2}$, where $\mathcal H(x)$ denotes the Heaviside function.
Notice that~\eqref{eq:one-d-problem} is nothing but~\eqref{eq:rough_PDE} with $d=1$, $\sigma=1$, and $\boldsymbol\beta=1$.

For the discrete projection we use the compatible pair $G_H/V_H$ with 
$V_H=\mathbb P_1(\mathcal T_H)+\mathcal B(\mathcal T_H)$.

Notice that the space $V_H$ consists of continuous piecewise quadratic 
functions,
but it is nonconforming with respect to $V$. Indeed, the derivative may jump at
interior nodes and the homogeneous Neumann condition is not imposed
strongly. We therefore equip $V_H$ with the following broken graph norm:
\begin{equation}\label{eq:broken_graph}
\begin{aligned}
\|v_H\|_{V_H}^{q}
=
\sum_{K\in\mathcal T_H}
\left(
\|v_H\|_{L^q(K)}^q
+
\|v_H'\|_{L^q(K)}^q
+
\|v_H''\|_{L^q(K)}^q
\right)
+
\sum_{z\in\mathcal F_H}
h_z^{1-q}
\left|
\jmp{v_H'}_z
\right|^q,
\end{aligned}
\end{equation}
whose associated duality map is:
\begin{equation}\label{eq:graph_duality}
\begin{aligned}
\Big< \CJ_{V_H}(r_H),v_H\Big>_{{V_H}^*,V_H}
={}&
\sum_{K\in\mathcal T_H}
\int_K
\left(
|r_H|^{q-2}r_Hv_H
+
|r_H'|^{q-2}r_H'v_H'
+
|r_H''|^{q-2}r_H''v_H''
\right)
\\
&+
\sum_{z\in\mathcal F_H}
h_z^{1-q}
\left|
\jmp{r_H'}_z
\right|^{q-2}
\jmp{r_H'}_z
\jmp{v_H'}_z,
\end{aligned}
\end{equation}
where $z\in\mathcal F_H$ are the nodes of the mesh and $h_z$ is the diameter of the patch $\omega_z$ of $z$.

Since $x_0=1/2$ will be a node of all the meshes considered below,
$v_H'(x_0)$ is in general not uniquely defined. Indeed, the discrete function
has two traces: $v_H'(x_0^-)$ and $v_H'(x_0^+)$. We therefore
extend the action of $f$ to $V(H)$ by taking the average:
\begin{equation}\label{eq:avg}
\avg{v_H'}_{x_0}
:=
\frac12
\left(
v_H'(x_0^-)+v_H'(x_0^+)
\right).
\end{equation}
This choice coincides with $v_H'(x_0)$ whenever the derivative is continuous
at $x_0$. Moreover, $\avg{v_H'}_{x_0}=\left<f,\CO_H(v_H)\right>_{V^*,V}$, where $\CO_H:V_H\to V$ can be defined as the $C^1$ Hermite interpolator such that:
\begin{equation}\label{eq:Hermite_OH}
\left\{
\begin{array}{rll}
\CO_H(v_H)(z)= & v_H(z), & \forall z\in \CF_H;\\\\
\CO_H(v_H)'(z)= & \avg{v_H'}_z, & \forall z\in\CF_H^i;\\\\
\CO_H(v_H)'(z)= & 0, & \forall z\in\CF_H^\partial.
\end{array}
\right.
\end{equation}

Notice that $\CO_H(v_H)\in V$, since it is a $C^1$ piecewise cubic function with $\CO_H(v_H)'(0)=\CO_H(v_H)'(1)=0$. Moreover, $\CO_H(v_H)=v_H$ for all $v_H\in V_H\cap V$, since such $v_H$ is a $C^1$ piecewise quadratic function with $v_H'(0)=v_H'(1)=0$. That is, $\CO_H$ satisfies Assumption~\ref{ass:extended}.

In the implementation, the expression~\eqref{eq:avg} is evaluated without computing derivatives. Indeed, let
$h_-$ and $h_+$ denote the lengths of the elements immediately to the
left and right of $x_0$, respectively, and set
$\varepsilon_\pm:=h_\pm/4$.  
We evaluate
$$
v_H'(x_0^\pm)
=
\frac{
3v_H(x_0)
-4v_H(x_0 \pm \varepsilon_\pm)
+v_H(x_0 \pm 2\varepsilon_\pm)
}{
\mp 2\varepsilon_\pm
}.
$$

Since functions in $V_H$ are quadratic on each element, these
one-sided formulas evaluate the corresponding derivative traces
exactly, up to numerical roundoff. 

The following projected source is subsequently used in the Neumann problem~\eqref{eq:Neumann}. Its zero-mean compatibility condition is incorporated directly into the mixed source-projection problem:
$$
\left\{
\begin{array}{rll}
\text{Find $(r_H,f_H,\lambda_f)\in V_H\times G_H\times\mathbb R$ such that} & \\
\displaystyle\Big< \CJ_{V_H}(r_H),v_H\Big>_{{V_H}^*,V_H}+\int_0^1 f_Hv_H=
& \avg{v_H'}_{x_0}, 
& \forall v_H\in V_H,
\\
\displaystyle\int_0^1 r_Hg_H
+
\lambda_f\int_0^1g_H
= & 0, & 
\forall g_H\in G_H,
\\
\displaystyle\int_0^1f_H= & 0, & 
\end{array}\right.
$$
which is nothing but problem~\eqref{eq:mixed_discrete_nonconf2}, with $G_H$ replaced by $G_H^0:=\left\{g_H\in G_H:\ \int_0^1g_H=0\right\}$. 

For the numerical experiments, we consider values $p\in\{2,4/3,5/4\}$, corresponding respectively to
$q\in\{2,4,5\}$. We first assess the approximation behavior on a sequence of uniform meshes. For each mesh $\mathcal T_H$, we recompute the projected source $f_H$ and then solve the regularized PDE on the same mesh $\mathcal T_H$ to obtain a discrete approximation $u_H\in\mathbb P_1(\mathcal T_H)$ (solution of~\eqref{eq:Neumann}). Thus, the reported error measures the full source-regularization and PDE-solution procedure rather than a finite-element approximation supplied directly with the singular right-hand side. 

\begin{figure}[t]
    \centering
    \includegraphics[width=0.485\textwidth]
    {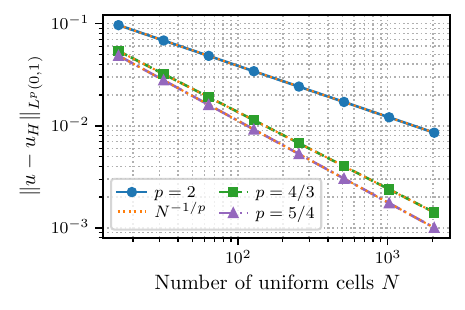}
    \hfill
    \includegraphics[width=0.485\textwidth]
    {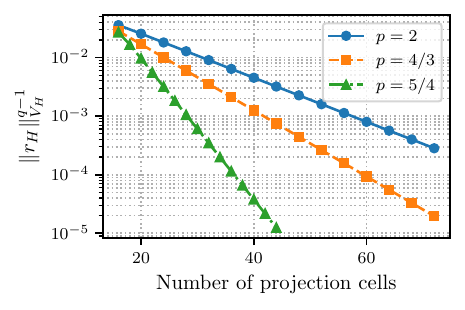}
    \caption{Convergence and adaptive source regularization for the one-dimensional Dirac-derivative problem.
    Left: $L^p$ error of the complete source-projection and PDE-solution procedure on uniform meshes for $p=2$, $p=4/3$, and $p=5/4$, together with the reference rates $N^{-1/p}$. Right: decay of the broken graph residual $\|r_H\|_{V_H}^{q-1}$ with respect to the number of cells in the adaptive projection mesh.
    }
    \label{fig:delta-derivative-convergence}
\end{figure}

Since the exact solution has a jump of unit magnitude, a continuous approximation resolving the transition over a region of width $O(H)$ has an $O(1)$ error over a set of measure $O(H)$. Hence,
$$
\|u-u_H\|_{L^p(0,1)}=O(H^{1/p}).
$$
For a uniform one-dimensional mesh, $N\simeq H^{-1}$, so the expected limiting rate is $N^{-1/p}$. This is also consistent with $u\in W^{s,p}(0,1)$ for every $s<1/p$. Figure~\ref{fig:delta-derivative-convergence}, left, confirms this behavior: the fitted rates are $0.500$, $0.750$, and $0.800$ for $p=2$, $p=4/3$, and $p=5/4$, respectively.

We next consider adaptive source projection. The projection mesh $\mathcal T_H$ is refined adaptively using the local
contributions of the broken graph residual
$\|r_H\|_{V_H}^{q-1}$. 
For all three values of $p$, we use the same maximum-marking strategy with threshold $\alpha=0.5$, i.e., an element is marked whenever its local contribution to the broken graph residual is at least one half of the largest local contribution.

Since different values of $p$ generate different adaptive meshes, comparison after a fixed number of refinement steps does not represent equal computational complexity. We therefore compare the residual against the actual number of cells in the projection mesh. Figure~\ref{fig:delta-derivative-convergence}, right, shows that, for the present example, the broken graph residual decays more rapidly as $p$ decreases.

To quantify the localization of the regularized transition, for a prescribed tolerance $\tau>0$ we define
$$
\delta_H(\tau)
:=\sup\Big\{|x-x_0| :  x\neq x_0 \hbox{ and } 
|u_H(x)-u(x)|>\tau\Big\}.
$$
Thus, $\delta_H(\tau)$ measures the half-width of the region around $x_0$ outside which the numerical solution agrees with the corresponding constant branch of the exact solution up to the tolerance $\tau$. Since $u_H$ is continuous and piecewise linear, the threshold crossings $|u_H-u|=\tau$ can be located exactly within each element.

\begin{figure}[t]
    \centering
    \includegraphics[width=0.485\textwidth]
    {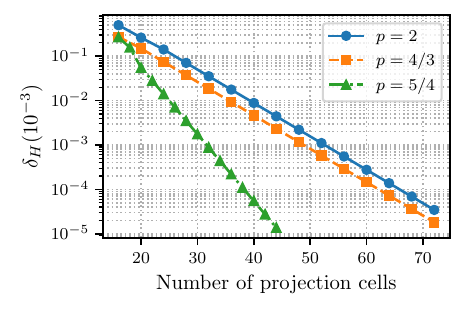}
    \hfill
    \includegraphics[width=0.485\textwidth]
    {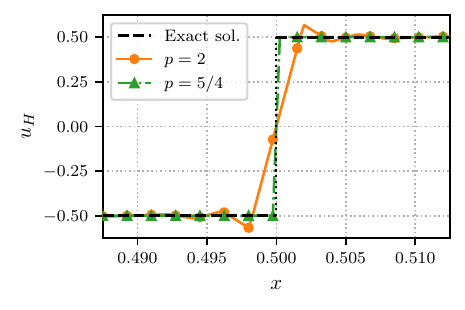}
    \caption{
        Effect of the Banach exponent on the localization of the regularized solution.
        Left: transition half-width $\delta_H(10^{-3})$ versus the number of cells in the adaptive projection mesh for $p=2$, $p=4/3$, and $p=5/4$.
        Right: local view near $x_0=1/2$ of the regularized solutions for $p=2$ and $p=5/4$ at matched projection complexity (36 projection cells). The exact discontinuous solution is shown for reference.
        }
    \label{fig:delta-derivative-solution}
\end{figure}

Figure~\ref{fig:delta-derivative-solution}, left, shows $\delta_H(10^{-3})$ against the number of cells in the adaptive projection mesh. The transition becomes increasingly localized as $p$ decreases. In particular, for comparable projection complexity, $p=4/3$ gives a narrower transition than $p=2$, while $p=5/4$ yields substantially stronger localization.

Figure~\ref{fig:delta-derivative-solution}, right, provides a direct comparison of the regularized solutions at matched projection complexity. We show $p=2$ and $p=5/4$, both with $36$ projection cells. The smaller value of $p$ produces a markedly sharper transition around $x_0$, in agreement with the transition-width results in the left panel.

\subsubsection{An electrostatic problem with a dipole source in a medium with anisotropic constant conductivity}\label{sec:dipole}

Let $\Omega$ be a simply connected domain. In the static regime, Maxwell’s equations imply that the electric field is curl-free and hence admits a scalar potential representation, which, upon substitution into Ampère’s law and taking the divergence, leads to the following diffusion-type equation for the potential
\begin{align}\left\{
    \begin{aligned}
    -\operatorname{div}(\sigma\nabla u) &= -\operatorname{div} J && \text{in } \Omega, \\
    (\sigma\nabla u)\cdot\bn  &= 0            && \text{on } \partial\Omega,
    \end{aligned}
    \right.
\end{align}
where $J$ is the source current density and $\sigma$ the electric conductivity. This model is most commonly used to describe electrical brain activity \cite{Hamalainen1993,Mosher1999,Sarvas1987}. When the primary current is highly localized around an interior
point $x_0\in\Omega$, it is natural to model it as a current dipole and set $J = \boldsymbol\beta \delta_{x_0}$ to obtain equation~\eqref{eq:rough_PDE}, for a given polarization vector $\boldsymbol\beta\neq \mathbf 0$.

In this experiment, we consider a strongly anisotropic conductivity tensor
$$
\sigma =
\begin{pmatrix}
10 & 0 \\
0 & 0.1
\end{pmatrix}.
$$
The computational domain is the square $\Omega \subset \mathbb{R}^2$ of side length $2$ centered at the origin. The dipole is located at $x_0=(0,0)$ with polarization vector $\boldsymbol\beta=(-1,-1)$.

We take $p=3/2$, and hence $q=3$. The dipole is
regularized using the previously defined space $G_H$ together with the test space
$
V_H=\mathbb P_1(\mathcal T_H)+\mathcal B(\mathcal T_H).
$

The space $V_H$ is $W^{1,q}$-conforming but nonconforming with respect to the graph space $V$ associated with the anisotropic operator. We therefore equip it with the following broken graph norm:
$$
\|v_H\|_{V_H}^q
=
\sum_{K\in\mathcal T_H}
\int_K
\left(
|v_H|^q
+
|\nabla v_H|^q
+
|\operatorname{div}(\sigma\nabla v_H)|^q
\right)
+\sum_{F\in\mathcal F_H}
h_F^{1-q}
\int_F
\left|
\jmp{(\sigma\nabla v_H)\cdot\bn_F}_F
\right|^q.
$$
See Section~\ref{app:graph-2d} for proofs of 
Assumptions~\ref{ass:Fortin}, \ref{ass:extended_norm}, and~\ref{ass:extended} involving this norm and $V_H$ space. 

For the dipole source, rather than introducing a discrete derivative of the Dirac delta, this quantity is evaluated using a centered four-point directional-difference formula along the unit direction $\boldsymbol\beta/|\boldsymbol\beta|$. The four evaluation points are chosen inside the element containing $x_0$.
Since functions in $V_H$ are cubic on each element, the formula evaluates the directional derivative exactly up to round-off provided that all stencil points remain in the same element. The initial mesh is chosen so that $x_0$ lies strictly inside an
interior element $K_0\in\mathcal T_H$, with $\overline K_0\cap\partial\Omega=\emptyset$. At every source-refinement level, the element containing
$x_0$ is identified and the stencil size is reduced until all four
evaluation points have strictly positive barycentric coordinates in
that same element. Thus, the same-element condition required for the
exact cubic directional-difference formula is explicitly enforced in
the computations.

By Proposition~\ref{prop:Oswald-2d}, the computed value equals $\langle f,\CO_Hv_H\rangle_{V^*,V}$, where $\CO_H$ is an averaging operator similar to~\eqref{eq:Oswald}, but with nodal values replaced by the degrees of freedom of the $C^1$ Hsieh--Clough--Tocher space (see~\eqref{eq:Oswald-2d}; such $\CO_H$ satisfies Assumption~\ref{ass:extended}).

We refine the source projection and the PDE approximation independently. We first perform twenty adaptive source-projection refinements and then freeze the resulting source $f_H$. We choose this number of projection steps so that no source-regularization plateau is observed over the range of PDE discretizations reported below. Starting from the final source-projection mesh $\mathcal T_H$, we
introduce a separate PDE mesh $\mathcal T_h$, which is subsequently
refined independently. On $\mathcal T_h$ we solve equation~\eqref{eq:Neumann}, and for $K\in\mathcal T_h$, the local a posteriori error indicator used to drive refinements is\footnote{Notice that, since $\sigma$ is constant and $u_h$ is piecewise linear, then
$
\div(\sigma\grad u_h)=0
$
inside each element.}
$$
\eta_{K,p}^p
=
h_K^{2p}
\left\|
f_H+\div(\sigma\grad u_h)
\right\|_{L^p(K)}^p
+
\sum_{F\in\mathcal F_K}
\frac{h_F^{p+1}}{\gamma_F}
\left\|
\jmp{\sigma\grad u_h\cdot\bn_F}_F
\right\|_{L^p(F)}^p,
$$
where $\gamma_F=2$ if $F\in\mathcal F_h^i$ and $\gamma_F=1$ otherwise. Thus, half of the contribution over each interior facet is assigned to each adjacent element. 

We use the following maximum marking strategy:
$$
\eta_{K,p}
\geq
\frac12
\max_{\widetilde K \in\mathcal T_h}\eta_{\widetilde K,p}.
$$

To evaluate the true error, we use the subtraction approach of~\cite{wolters_et_al_2007} for the original dipole problem. With the present sign convention, the singular part of the exact solution $u$ is
$$
u_0(x_1,x_2)
=
-\frac{1}{2\pi}
\frac{x_1+100x_2}
{x_1^2+100x_2^2},
$$
and the remaining smooth correction $w:=u-u_0$ satisfies $\operatorname{div}(\sigma\nabla w)=0$ in $\Omega$ and $(\sigma\nabla w)\cdot\bn=-(\sigma\nabla u_0)\cdot\bn$ on $\partial\Omega$, so that the total solution satisfies the homogeneous flux condition; the additive constant in $w$ is fixed so that $u$ has zero mean. The $L^p$ error on the element containing $x_0$ is evaluated separately using a singularity-adapted quadrature.

\begin{figure}[t]
    \centering
    \begin{subfigure}[t]{0.44\textwidth}
        \centering
        \includegraphics[width=0.85\textwidth]
        {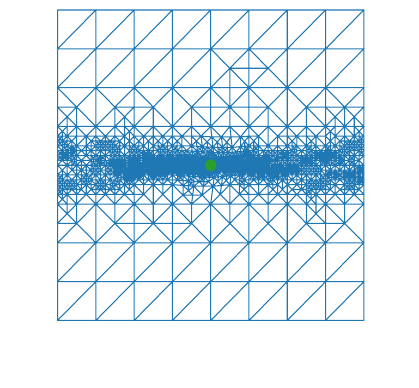}
        \caption{Final PDE-adapted mesh.}
        \label{fig:exp4-mesh}
    \end{subfigure}
    \hfill
    \begin{subfigure}[t]{0.54\textwidth}
        \centering
        \includegraphics[width=\textwidth]
        {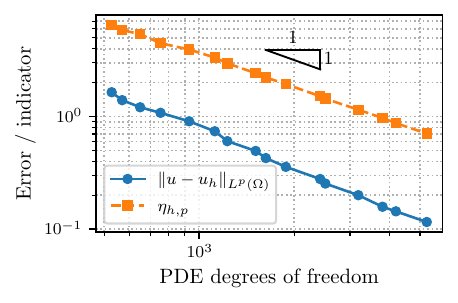}
        \caption{True $L^p$ error and global a posteriori error indicator.}
        \label{fig:exp4-convergence}
    \end{subfigure}
    \caption{Anisotropic dipole problem with $p=3/2$. Left: adaptive PDE mesh after the source projection has been sufficiently resolved and frozen. Right: true $L^p$ error and global a posteriori error indicator 
    $\eta_{h,p}^p:=
\sum_{K\in\mathcal T_h}\eta_{K,p}^p$ 
versus the number of PDE degrees of freedom.}
    \label{fig:exp4-results}
\end{figure}

Strictly speaking, the PDE global error indicator $\eta_{h,p}$ of Figure~\ref{fig:exp4-results} is associated with the discretization error of the frozen regularized source. If $u^H$ denotes the exact solution corresponding to $f_H$, then
$$
\|u-u_h\|_{L^p(\Omega)}
\leq
\|u-u^H\|_{L^p(\Omega)}
+
\|u^H-u_h\|_{L^p(\Omega)}.
$$
The first term is the source-regularization error and remains fixed during the PDE-adaptive loop. By refining the source projection sufficiently before starting this loop, this contribution remains below the PDE discretization error over the range considered here. Consequently, the true error $\|u-u_h\|_{L^p(\Omega)}$ and the PDE global error indicator $\eta_{h,p}$ display the same asymptotic behavior.

Figure~\ref{fig:exp4-results} summarizes the experiment. In Figure~\ref{fig:exp4-results}\subref{fig:exp4-mesh}, the PDE-adapted mesh shows refinement not only around the dipole but also along the thin horizontal layer generated by the strongly anisotropic conductivity. Figure~\ref{fig:exp4-results}\subref{fig:exp4-convergence} compares the true $L^p$ error with the a posteriori error indicator. Both quantities exhibit the same asymptotic decay, and the $1$--$1$ triangle indicates the observed order-one convergence with respect to the number of PDE degrees of freedom.

\section{Conclusions}

We have extended the negative-norm source-projection approach of~\cite{millar_muga_rojas_vanderzee_2021} to the case in which the discrete test space used to compute the projection is nonconforming with respect to the continuous test space. The main difficulty in this setting is that the original rough functional may not be well defined on the discrete test functions. We overcome this through smoothing/averaging operators and formulate the regularization as a residual-minimization problem in an appropriate extended sum space. Under the stated stability and compatibility assumptions, the resulting mixed formulation is well posed, provides a quasi-optimal approximation of the rough source in the relevant dual norm, and admits a posteriori control through the discrete residual representative.

The numerical experiments illustrate different aspects of the approach. For a Dirac source on an L-shaped domain, conforming and nonconforming source projections lead to comparable subsequent Crouzeix--Raviart and SIP-DG approximations; the computations also show explicitly that an insufficiently resolved source projection eventually limits the accuracy of the PDE approximation, whereas a sufficiently accurate regularization allows the expected discretization rate to be recovered. For the one-dimensional derivative of a Dirac delta, the complete source-projection/PDE procedure attains the expected uniform-mesh rate $N^{-1/p}$. Under adaptive source refinement, the computations show that, for this example, decreasing $p$ produces both a faster decay of the broken graph residual and a substantially sharper localization of the regularized transition, as measured by the transition width $\delta_H(10^{-3})$. Finally, the anisotropic dipole experiment demonstrates that the same projection strategy can be combined with an independent adaptive PDE solve in two dimensions; after sufficiently resolving and freezing the source regularization, the true $L^p$ error and the PDE global a posteriori error indicator exhibit the same asymptotic behavior, while the adaptive mesh resolves both the region around the dipole and the anisotropic layer generated by the conductivity tensor.

Taken together, these results show that nonconforming discrete test spaces provide a viable alternative to constructing globally conforming approximations of highly regular test spaces required by rough source terms, while retaining the approximation properties of the negative-norm projection framework.

\subsection*{Acknowledgements}
IM was supported by the Agencia Nacional de Investigaci\'on y Desarrollo (ANID, Chile) through FONDECYT Regular project 1230091.
SR acknowledges support from ANID through FONDECYT Regular project 1240643, and from the National Center for Artificial Intelligence (CENIA), Basal ANID FB210017.
The research of KvdZ was funded by the Engineering and Physical Sciences Research Council (EPSRC, UK) under grant EP/W010011/1.
PV was supported by ANID through FONDECYT Iniciaci\'on project 11251691, and gratefully acknowledges the School of Mathematics at Monash University for its hospitality during a visit, funded by a Robert Bartnik Visiting Fellowship, in which this work was finalized.

\appendix
\section{Verification of Assumptions}\label{sec:appendix}
This appendix verifies Assumptions~\ref{ass:Fortin}, \ref{ass:extended_norm} and~\ref{ass:extended} for each pair
$(G_H,V_H)$ used in Section~\ref{sec:applications} where $V_H\not\subset V$ is nonconforming. We begin with a general hypothesis on the norms used.

\subsection{General $L^q$-based norms results}\label{sec:norms}
Fix $1<q<\infty$ and let $p:=q/(q-1)$. We consider the following hypothesis:

\begin{hypothesis}\label{ass:norms}
There are finitely many measure spaces $(D_k,\mu_k)$, positive integers $(m_k)$, and linear maps $A_k:V(H)\to L^q(D_k,\mu_k;\mathbb R^{m_k})$ such that the seminorm\footnote{$|\cdot|$ denotes the Euclidean norm on $\mathbb R^{m_k}$.}
\begin{equation}\label{eq:H}
  |z|_H^q:=\sum_k\int_{D_k}|A_kz|^q\,d\mu_k,\qquad z\in V(H),
\end{equation}
satisfies $|w_H|_H=\|w_H\|_{V_H}$ for all $w_H\in V_H$, and 
$$c_1\|v\|_V\le|v|_H\le c_2\|v\|_V,\quad \forall v\in V,$$ 
with constants $c_1,c_2>0$ independent of $H$.
\end{hypothesis} 

Notice that $|\cdot|_H$ has to be thought of as the extension of the broken norm of $V_H$ to $V(H)$ by the same formula. Given $z=v+v_H\in V(H)$, consider the map $z\mapsto [v]$ from $V(H)$ to the quotient space $V/(V\cap V_H)$. Notice that this map is independent of the decomposition of $z$ used. Set
\begin{equation}\label{eq:sum-norm}
  \|z\|_{V(H)}:=\Big(|z|_H^q+\rho(z)^q\Big)^{1/q},
\end{equation}
where 
\begin{equation}\label{eq:rho}
  \rho(z):=\|[v]\|=\min_{w_H\in V\cap V_H}\|v+w_H\|_V.
\end{equation}

\begin{lemma}\label{lem:rho}
The minimum in~\eqref{eq:rho} is attained, $\rho$ is a seminorm on $V(H)$, and $\rho(z)=0$ implies $z\in V_H$. Consequently, \eqref{eq:sum-norm} is a norm on $V(H)$.
\end{lemma}

\begin{proof}
The minimum is attained because $V\cap V_H$ is finite dimensional. 
The fact that $\rho$ is a seminorm on $V(H)$ is a direct consequence of the fact that $\rho$ is defined based on the norm of the quotient space $V/(V\cap V_H)$.
If $\rho(z)=0$, then $v+w_H=0$ for some $w_H\in V\cap V_H$, so $v\in V_H$ and $z\in V_H$. Finally, if $\|z\|_{V(H)}=0$, then $\rho(z)=0$, so $z\in V_H$, and $|z|_H=\|z\|_{V_H}=0$ gives $z=0$.

\end{proof}

We can now show that~\eqref{eq:sum-norm} satisfies Assumption~\ref{ass:extended_norm} with constants independent of $H$, which answers the question raised in Remark~\ref{rem:stable_decomp}.

\begin{proposition}\label{prop:sum-norm-assumption}
Under Hypothesis~\ref{ass:norms}, the norms $\|\cdot\|_V$, $\|\cdot\|_{V_H}$ and~\eqref{eq:sum-norm} satisfy Assumption~\ref{ass:extended_norm} with constants depending only on $c_1$, $c_2$ and $q$ (in particular, they are independent of $H$). More precisely:
\begin{align}
  &c_1\|v\|_V\le\|v\|_{V(H)}\le(1+c_2^q)^{1/q}\|v\|_V, &\forall\,v\in V; \label{eq:sum-norm-V}\\
  &\|w_H\|_{V(H)}=\|w_H\|_{V_H}, &\forall\,w_H\in V_H. \label{eq:sum-norm-discrete}
\end{align}
Moreover, every $z\in V(H)$ can be decomposed into $z=v+v_H$, with $v\in V$ and $v_H\in V_H$, such that $\|v\|_V=\rho(z)$ and
\begin{equation}\label{eq:sum-norm-decomp}
  \|v\|_{V(H)}\le(1+c_2^q)^{1/q}\,\|z\|_{V(H)},\qquad \|v_H\|_{V(H)}\le(1+c_2^{p})^{1/p}\|z\|_{V(H)}.
\end{equation}
\end{proposition}

\begin{proof}
Let $v\in V$. 
Since~\eqref{eq:rho} gives $\rho(v)\le\|v\|_V$, by Hypothesis~\ref{ass:norms} we have:
$$
  c_1^q\|v\|_V^q\le|v|_H^q\le\underbrace{|v|_H^q+\rho(v)^q}_{=\|v\|_{V(H)}^q}\le(c_2^q+1)\|v\|_V^q,
$$
which is~\eqref{eq:sum-norm-V}. Let $w_H\in V_H$. Since $\rho(w_H)=0$, we have  $\|w_H\|_{V(H)}=|w_H|_H=\|w_H\|_{V_H}$, which is~\eqref{eq:sum-norm-discrete}. Given $z=w+z_H\in V(H)$, let $\tilde v_H\in V\cap V_H$ attain the minimum in~\eqref{eq:rho} and define the decomposition $z=v+v_H$, with $v:=w+\tilde v_H\in V$ and $v_H:=z-v\in V_H$. Notice that $\rho(z)=\|v\|_V$. Thus, by~\eqref{eq:sum-norm-V}, we have
$$\|v\|_{V(H)}\le(1+c_2^q)^{1/q}\|v\|_V=(1+c_2^q)^{1/q}\rho(z)\le(1+c_2^q)^{1/q}\|z\|_{V(H)}.$$ 
On the other hand, we have
$$
  \|v_H\|_{V(H)}=|z-v|_H\le|z|_H+|v|_H\le|z|_H+c_2\|v\|_V=|z|_H+c_2\rho(z)\le(1+c_2^{p})^{1/p}\|z\|_{V(H)}.\qedhere
$$
\end{proof}

\begin{proposition}\label{prop:sum-norm-geometry}
Under Hypothesis~\ref{ass:norms}, assume that $V$ and $V^*$ are strictly convex and reflexive Banach spaces.
Then $V(H)$, endowed with~\eqref{eq:sum-norm}, is a reflexive Banach space which is strictly convex and smooth, with strictly convex $V(H)^*$.
\end{proposition}
\begin{proof}
We first show that $V(H)$, endowed with~\eqref{eq:sum-norm}, is a reflexive Banach space. Consider the finite dimensional (closed) subspace $M:=\{(m,-m):m\in V\cap V_H\}\subset V\times V_H$. 
We will prove that $V(H)$ is isomorphic to the quotient space
$(V\times V_H)/M$, and since the latter is reflexive and complete, then $V(H)$ will also be reflexive and complete.

If $v+v_H=\widetilde v + \widetilde v_H\in V(H)$, then $v-\widetilde v=\widetilde v_H-v_H\in V\cap V_H$ and the difference $(v,v_H)-(\widetilde v,\widetilde v_H)$ is in $M$. Hence, the equivalence class of $(v,v_H)$ equals the class of $(\widetilde v,\widetilde v_H)$. Conversely, if $(v,v_H)-(\widetilde v,\widetilde v_H)=(m,-m)$ for some $m\in V\cap V_H$, then 
$v+v_H=\widetilde v+m+\widetilde v_H-m=\widetilde v+\widetilde v_H$.
Thus, the map
$$
\begin{array}{rl}
B: & V(H)\to (V\times V_H)/M\\
 & v+v_H\mapsto [(v,v_H)]
\end{array}
$$
is a bijection. We endow the space $(V\times V_H)/M$ with the quotient norm:
\begin{equation}\label{eq:q_norm}
\big\|[v,v_H]\big\|:=\inf\Big\{\|\widetilde v\|_V+\|\widetilde v_H\|_{V_H}: \widetilde v+\widetilde v_H=v+v_H\Big\}.  
\end{equation}
Therefore, using the decomposition $z=\widetilde v+\widetilde v_H$ 
where the infimum in~\eqref{eq:q_norm} is attained, we have 
$\|z\|_{V(H)}\leq \|\widetilde v\|_{V(H)}+\|\widetilde v_H\|_{V(H)}\leq
(1+c_2^q)^{1\over q}\big\|[\widetilde v,\widetilde v_H]\big\|$.
Conversely, using the stable decomposition $z=v+v_H$ of Proposition~\ref{prop:sum-norm-assumption}, we have 
$\big\|[v,v_H]\big\|\leq \|v\|_V+\|v_H\|_{V_H}\leq {1\over c_1}\|v\|_{V(H)}+\|v_H\|_{V(H)}\lesssim \|z\|_{V(H)}$.
Thus, $V(H)$ and $(V\times V_H)/M$ are isomorphic.

 
Next, we show that $V(H)$ is strictly convex. Assume the existence of $z_1,z_2\in V(H)$ with $\|z_1\|_{V(H)}=\|z_2\|_{V(H)}=\|\bar z\|_{V(H)}$, where $\bar z:=\frac12(z_1+z_2)$. 
We will show that $\|z_1-z_2\|_{V(H)}=0$ (i.e., $z_1=z_2$, proving strict convexity of $V(H)$). 

Since $|\cdot|_H$ and $\rho$ are seminorms, we have:
$$
  |\bar z|_H\le{|z_1|_H+|z_2|_H\over 2}\qquad\hbox{ and }\qquad \rho(\bar z)\le{\rho(z_1)+\rho(z_2)\over 2}.
$$
It follows that
$$\begin{array}{rl}
  \|\bar z\|_{V(H)}^q=
  |\bar z|_H^q+\rho(\bar z)^q
  \leq & \displaystyle
  2^{-q}\big(|z_1|_H+|z_2|_H\big)^q + 2^{-q}
  \big(\rho(z_1)+\rho(z_2)\big)^q\\\\
  \leq & 2^{{q\over p}-q}\big(|z_1|_H^q+|z_2|_H^q\big) + 2^{{q\over p}-q}
  \big(\rho(z_1)^q+\rho(z_2)^q\big)\\\\
  = & {1\over2}\big(\|z_1\|_{V(H)}^q+\|z_2\|_{V(H)}^q\big)=
  \|\bar z\|_{V(H)}^q.
\end{array}
  $$
Hence, all inequalities are equalities, which implies
\begin{equation}\label{eq:identities}
  |z_1|_H=|z_2|_H=|\bar z|_H\qquad\hbox{ and }\qquad \rho(z_1)=\rho(z_2)=\rho(\bar z).
\end{equation}

By the first identity in~\eqref{eq:identities}, we have $|\bar z|_H^q=\frac12\big(|z_1|_H^q+|z_2|_H^q\big)$, which implies
$$
  \sum_k\int_{D_k}\Big(\tfrac12|A_kz_1|^q+\tfrac12|A_kz_2|^q-\big|\tfrac12(A_kz_1+A_kz_2)\big|^q\Big)\,d\mu_k=0 .
$$
The integrand is nonnegative and vanishes only where $A_kz_1=A_kz_2$, because the function $s\mapsto|s|^q$ is strictly convex on $\mathbb R^{m_k}$ ($q>1$); hence $A_kz_1=A_kz_2$ $\mu_k$-a.e., and $|z_1-z_2|_H=0$. 

On the other hand, 
let $v_i\in V$ attain $\rho(z_i)=\|v_i\|_V$. By the second identity in~\eqref{eq:identities}, $\|v_1\|_V=\|v_2\|_V=\rho(\bar z)$.
Since $\bar z-\frac12(v_1+v_2)=\frac12\big((z_1-v_1)+(z_2-v_2)\big)\in V_H$,
we have:
$$
  \rho(\bar z)\le\big\|\tfrac12(v_1+v_2)\big\|_V\le\tfrac12\big(\|v_1\|_V+\|v_2\|_V\big)=\rho(\bar z).
$$
Thus, $v_1=v_2$ (by strict convexity of $V$), so that $z_1-z_2=(z_1-v_1)-(z_2-v_2)\in V_H$ implying $\rho(z_1-z_2)=0$.

We now show that the norm of $V(H)$ is G\^ateaux differentiable on $V(H)\setminus\{0\}$. Take $z,d\in V(H)\setminus\{0\}$. The function $t\mapsto|z+td|_H^q=\sum_k\int_{D_k}|A_kz+tA_kd|^q\,d\mu_k$ is differentiable, with derivative at $t=0$ equal to $q\sum_k\int_{D_k}|A_kz|^{q-2}(A_kz\cdot A_kd)\,d\mu_k$,
which is linear in $d$ and bounded by $q|z|_H^{q-1}|d|_H$. 
As for $\rho$, if $\rho(z)=0$, then $z\in V_H$ and $\rho(z+td)=|t|\rho(d)$, so $t\mapsto\rho(z+td)^q$ has derivative $0$ at $t=0$, since $q>1$. If $\rho(z)>0$, let $v\in V$ attain $\rho(z)=\|v\|_V$, and let $\varphi_v\in V^*$ be its norming functional (i.e.,  $\|\varphi_v\|_{V^*}=1$ and $\left<\varphi_v,v\right>_{V^*,V}=\|v\|_V$). Since $V^*$ is strictly convex, $V$ is smooth \cite[Ch.~II, Theorem~1.3~ii)]{cioranescu_1990}, so $\varphi_v$ is unique and is the G\^ateaux derivative of $\|\cdot\|_V$ at $v$~\cite[Ch.~I, Theorem~3.5]{cioranescu_1990}. That is, for any $w\in V$, we have 
$$
\|v+tw\|_V = \|v\|_V + t\left<\varphi_v,w\right>_{V^*,V}+o(t),
\qquad\hbox{ with}\quad o(t)/t \to 0 \hbox{ as } t\to 0.
$$
Let $d=d_V+d_H\in V(H)$ be a decomposition of $d$. 
Since $v$ minimizes $\|\cdot\|_V$ on $v+(V\cap V_H)$, then $\varphi_v$ vanishes on $V\cap V_H$. This implies that the map 
$d\mapsto \left<\varphi_v,d_V\right>_{V^*,V}$ is well-defined (i.e., independent of the chosen decomposition), linear and bounded\footnote{In particular, we can decompose $d=d_V+d_H$ using the stable decomposition from Proposition~\ref{prop:sum-norm-assumption} and observe that $\left<\varphi_v,d_V\right>_{V^*,V}
\leq\|d_V\|_{V}\leq c_1^{-1}\|d_V\|_{V(H)}\leq c_1^{-1}(1+c_2^q)^{1\over q}\|d\|_{V(H)}$.}. 
Moreover, for any $w_H\in V\cap V_H$, we have
$$\|v\|_V+t\left<\varphi_v,d_V\right>_{V^*,V}=
\left<\varphi_v,v+td_V\right>_{V^*,V}=
\left<\varphi_v,v+td_V+w_H\right>_{V^*,V} \leq \|v+td_V+w_H\|_V,
$$
because $\|\varphi_v\|_{V^*}=1$. In particular,
since $\rho(z+td)=\min_{w_H\in V\cap V_H}\|v+td_V+w_H\|_V$ and $\|v\|_V=\rho(z)$, we have
$$
\rho(z)+t\left<\varphi_v,d_V\right>_{V^*,V}
\leq \rho(z+td)\le\|v+td_V\|_V=\rho(z)+t\left<\varphi_v,d_V\right>_{V^*,V}+o(t),
$$
which implies that $t\mapsto\rho(z+td)$ is differentiable at $0$ with derivative $\left<\varphi_v,d_V\right>_{V^*,V}$. In other words, $\left<\varphi_v,d_V\right>_{V^*,V}$ is the G\^ateaux derivative of $\rho(z)$ in the direction $d=d_V+d_H$. 
Therefore, for $q>1$,  $\|\cdot\|_{V(H)}^q=|\cdot|_H^q+\rho(\cdot)^q$ is G\^ateaux differentiable on $V(H)$, and $\|\cdot\|_{V(H)}$ is G\^ateaux differentiable at every $z\neq0$.
 
 Consequently, $V(H)$ is smooth \cite[Ch.~I, Theorem~3.5]{cioranescu_1990}, and, since $V(H)^{**}=V(H)$ is smooth, $V(H)^*$ is strictly convex \cite[Ch.~II, Theorem~1.3~i)]{cioranescu_1990}.
\end{proof}

The assumption on $V$ in Proposition~\ref{prop:sum-norm-geometry} is not an additional requirement in the applications of Section~\ref{sec:applications}, as the following remark shows.

\begin{remark}\label{rem:geometry-V}
If Hypothesis~\ref{ass:norms} holds with $c_1=c_2=1$ (as in the three applications of Section~\ref{sec:applications}), then the assumptions on $V$ in Proposition~\ref{prop:sum-norm-geometry} are satisfied. Indeed, $v\mapsto(A_kv)_k$ is then a linear isometry of $V$ onto a closed subspace of $L:=\prod_kL^q(D_k,\mu_k;\mathbb R^{m_k})$, normed by $\|(\xi_k)_k\|_L^q:=\sum_k\|\xi_k\|_{L^q(D_k,\mu_k;\mathbb R^{m_k})}^q$, which is reflexive, strictly convex and smooth since $1<q<\infty$. These properties pass to closed subspaces, so $V$ is reflexive, strictly convex and smooth; since $V^{**}=V$ is smooth, $V^*$ is strictly convex~\cite[Ch.~II, Theorem~1.3~i)]{cioranescu_1990}.
\end{remark}

Condition~\eqref{Fortin1} of Assumption~\ref{ass:Fortin} is stated in the norm of $V(H)$, whereas the estimates of the upcoming Sections~\ref{app:CR}--\ref{app:graph-2d} are naturally obtained in the norm of $V_H$. The next lemma connects both.
 
\begin{lemma}\label{lem:sum-norm-Fortin}
If $\Pi:V\to V_H$ satisfies $\|\Pi v\|_{V_H}\le C\|v\|_V$ for all $v\in V$, then $\|\Pi v\|_{V(H)}\le(C/c_1)\|v\|_{V(H)}$ for all $v\in V$, which is~\eqref{Fortin1} with $C_\Pi=C/c_1$.
\end{lemma}

\begin{proof}
By~\eqref{eq:sum-norm-discrete} and~\eqref{eq:sum-norm-V}, $\|\Pi v\|_{V(H)}=\|\Pi v\|_{V_H}\le C\|v\|_V\le(C/c_1)\|v\|_{V(H)}$.

\end{proof}

Finally, with the norm~\eqref{eq:sum-norm}, the constants in the proof of Theorem~\ref{thm:projection1} and in Remark~\ref{rem:adjoint} can be made explicit.
 
\begin{remark}\label{rem:sum-norm-constants}
(i) The extended Fortin operator $\widetilde\Pi(v+v_H):=\Pi v+v_H$ of the proof of Theorem~\ref{thm:projection1} satisfies, by~\eqref{eq:sum-norm-decomp} and Lemma~\ref{lem:sum-norm-Fortin}, $\|\widetilde\Pi z\|_{V(H)}\le\big((1+c_2^q)^{1/q}C_\Pi+\max\{1,c_2\}\,2^{1/p}\big)\|z\|_{V(H)}$.\\
(ii) The extension of $\CO_H$ in Remark~\ref{rem:adjoint} satisfies $$\|\CO_Hz\|_V\le\|v\|_V+\|\CO_H\|\,\|v_H\|_{V_H}\le(1+\max\{1,c_2\}\,2^{1/p}\|\CO_H\|)\|z\|_{V(H)},$$
with the decomposition $z=v+v_H$ of Proposition~\ref{prop:sum-norm-assumption}.
\end{remark}

\subsection{Nonconforming Crouzeix--Raviart pair (Sections~\ref{sec:CR} and~\ref{sec:DG})}\label{app:CR}

Consider the space $V=W_0^{1,q}(\Omega)$ and its nonconforming discretization
$V_H=\mathcal{CR}(\CT_H)+\CB(\CT_H)$ endowed with the norm defined in~\eqref{eq:VHnorm}, together with the space $G_H\eq\spn\{\mathbbm{1}_K\}_{K\in\CT_H}$. The norm~\eqref{eq:VHnorm} extends to $V(H)$ by the same formula,
$|z|_H^q=\sum_{K\in\CT_H}\sum_{i=1}^d\|\partial_iz\|_{q,K}^q$, which is of the form~\eqref{eq:H}, with $m_k=d$, $D_k=K$ and 
$A_Kz:=\nabla(z|_K)\in L^q(K,\mathbb R^d)$. For $v\in V=W_0^{1,q}(\Omega)$, the broken derivatives are the weak derivatives, so that $|v|_H=\|v\|_V$ for the norm of Example~\ref{ex:dmap}. Hence Hypothesis~\ref{ass:norms} holds, with $c_1=c_2=1$, and we endow $V(H)$ with the norm~\eqref{eq:sum-norm}.
 
\begin{proposition}\label{prop:norm_compatibility}
The norms $\|\cdot\|_V$, $\|\cdot\|_{V_H}$ and $\|\cdot\|_{V(H)}$ satisfy Assumption~\ref{ass:extended_norm}, with mesh-independent constants.
\end{proposition}
\begin{proof}
Hypothesis~\ref{ass:norms} holds, so Proposition~\ref{prop:sum-norm-assumption} applies.

\end{proof}
 
Next, we verify the Fortin Assumption~\ref{ass:Fortin}.

\begin{proposition}\label{Fortin_P0CR}
      $V_H$ and $G_H$ satisfy Assumption~\ref{ass:Fortin}. That is, there exists a Fortin operator $\Pi:V\to V_H$ verifying \eqref{Fortin1} and \eqref{Fortin2}, with a mesh-independent constant $C_{\Pi}>0$, and such that $\Pi w_H=w_H$ for all $w_H\in V\cap V_H$.
\end{proposition}

\begin{proof}
    Let $\CI_H^{\rm CR}:W^{1,1}_0(\Omega)\to V_H$ be the global Crouzeix--Raviart interpolation operator (see \cite[Chapter 36]{ern_guermond_2021b}). For any $K\in\CT_H$, the restriction of $\CI_H^{\rm CR}$ to the element $K$ satisfies (see \cite[Lemma 36.1]{ern_guermond_2021b}):
    \begin{align}\label{eq:CR_app}
        \left\|v-\CI_{H}^{\rm CR}v\right\|_{q,K}+h_K\left\|\grad\left(v-\CI_{H}^{\rm CR}v\right)\right\|_{q,K}\lesssim h_K\|\grad v\|_{q,K}\,,\qquad\forall v\in V,
    \end{align}
    where $h_K={\rm diam}(K)$. As a consequence, $\CI_H^{\rm CR}$ is uniformly bounded with respect to mesh parameters, that is,
    \begin{align}\label{eq:boundedness_CR}
        \left\|\CI_H^{\rm CR}v\right\|_{V_H}\leq \|v\|_{V}+\left\|v-\CI_H^{\rm CR}v\right\|_{V_H}\lesssim\|v\|_{V}\,,\qquad\forall v\in V.
    \end{align}
    Now, let $\Pi:V\to V_H$ be the (Fortin) operator defined by:
    \begin{align*}
        \Pi v\eq\CI_H^{\rm CR}v+\sum_{K\in\mathcal T_H}\alpha_K b_K\,,
    \end{align*}
    where the coefficients $\alpha_K\in\mathbb{R}$ are chosen to satisfy the Fortin condition~\eqref{Fortin2}, i.e., 
    \begin{align}
        \int_{K}\Pi v=\int_{K}v\,,\qquad\forall v\in V \,\hbox{ and }\, \forall K\in \mathcal T_H.
    \end{align}
   As a consequence,
    \begin{align}
        \alpha_K=\left(\int_{K}b_K\right)^{\!-1}\int_{K}\left(v-\CI_H^{\rm CR}v\right).
    \end{align}
    Thanks to~\eqref{eq:CR_app} and the fact that $\int_{K}b_K=C|K|$ for a mesh-independent constant $C$ (see~\cite[Appendix A]{millar_muga_rojas_vanderzee_2021}), we conclude that
    \begin{align*}
        |\alpha_K|\lesssim\frac{1}{|K|}\|v-\CI_H^{\rm CR}v\|_{q,K}|K|^{1/p}&=\frac{1}{|K|^{1/q}}\|v-\CI_H^{\rm CR}v\|_{q,K}\lesssim\frac{h_K}{|K|^{1/q}}\|\grad v\|_{q,K}.
    \end{align*}
    To prove the boundedness of $\Pi$, we recall \cite[Lemma 1.101]{ern2013theory} to get
    \begin{align*}
        \|\grad b_K\|_{q,K}\lesssim\frac{|K|^{1/q}}{\rho_K}\,,
    \end{align*}
    where $\rho_K$ denotes the radius of the largest ball inscribed in $K$. Thus,
    \begin{align}\label{eq:semi_bubble}
        \|\grad(\alpha_K b_K)\|_{q,K}=|\alpha_K|\|\grad b_K\|_{q,K}\lesssim\frac{h_K}{\rho_K}\|\grad v\|_{q,K}\lesssim\|\grad v\|_{q,K} \,,
    \end{align}
    by the shape-regularity assumption.
    As a consequence, we have
    \begin{align}\label{eq:final_Fortin}
        \|\Pi v\|_{V_H}^q=\sum_{K\in\mathcal T_H}\|\grad\Pi v\|_{q,K}^q\leq 2^{q-1}\sum_{K\in\mathcal T_H}\left(\left\|\grad\CI_H^{\rm CR}v\right\|_{q,K}^q+\|\grad(\alpha_K b_K)\|_{q,K}^q\right)\lesssim\|v\|_{V}^q,
    \end{align}
    thanks to H\"older inequality, \eqref{eq:boundedness_CR}, and \eqref{eq:semi_bubble}. Moreover, if $w_H=c_H+\sum_K\gamma_Kb_K\in V\cap V_H$ with $c_H\in\mathcal{CR}(\CT_H)$, then $\CI_H^{\rm CR}w_H=c_H$ (since the bubbles vanish on the facets). Thus, $\alpha_K=\gamma_K$ and  $\Pi w_H=w_H$.
    Finally, combining Lemma~\ref{lem:sum-norm-Fortin} with~\eqref{eq:final_Fortin} we get
    $$
    \|\Pi v\|_{V(H)}=\|\Pi v\|_{V_H}\lesssim \|v\|_V\le\|v\|_{V(H)}\,,
    $$
    which is~\eqref{Fortin1}.
    
\end{proof}

Finally, we verify Assumption~\ref{ass:extended} for the operator~\eqref{eq:Oswald}.
 
\begin{proposition}\label{prop:Oswald-CR}
The operator $\CO_H:V_H\to V$ defined by~\eqref{eq:Oswald}, with $\alpha_i(v_H)=0$ at the boundary vertices, satisfies Assumption~\ref{ass:extended}.
\end{proposition}
 
\begin{proof}
The operator is linear. Since $\alpha_i(v_H)=0$ at the boundary vertices and the bubbles vanish on $\partial\Omega$, we have $\CO_Hv_H\in\mathring{\mathbb P}_1(\CT_H)+\CB(\CT_H)\subset W_0^{1,q}(\Omega)=V$.
Now consider $w_H\in V_H\cap V$. Since $w_H$ is continuous, at each interior node $x_i$ of the mesh and every $K\in\omega_i$, we have $(w_H|_K)(x_i)=w_H(x_i)$. Thus, $\alpha_i(w_H)=w_H(x_i)$ at the interior nodes. The latter also holds at the boundary vertices, since $w_H$ vanishes on $\partial\Omega$. Moreover, writing $w_H=c_H+\sum_K\gamma_Kb_K$ with $c_H\in\mathcal{CR}(\CT_H)$, then $c_H\in V$ (since every $b_K\in V$ as well). Therefore,  $w_H\in\mathring{\mathbb P}_1(\CT_H)+\CB(\CT_H)$ and $\CO_Hw_H=\sum_iw_H(x_i)\,\phi_i=w_H$.

\end{proof}

\subsection{One-dimensional graph-space projection (Section~\ref{sec:one-dim})}\label{app:1d}

Consider $V = \{v\in W^{2,q}(0,1) : v'(0)=v'(1)=0\}$, endowed with the graph norm $\|\cdot\|_V$ of Section~\ref{sec:diracdeltaderivative} (with $\sigma=1$) and its nonconforming discretization 
$V_H = \mathbb{P}_1(\CT_H)+\CB(\CT_H)$\footnote{Notice that in one dimension, $V_H$ coincides
with the space of globally continuous piecewise quadratic functions.}, endowed with the
broken graph norm $\|\cdot\|_{V_H}$ defined in~\eqref{eq:broken_graph}. For $z\in V(H)$ and $K\in\CT_H$ we have $z|_K\in W^{2,q}(K)\subset C^1(\overline K)$, so the jumps $\jmp{z'}_{x_i}$ ($x_i\in\CF_H$, with the convention of Section~\ref{sec:discrete-spaces} at $x_i\in\{0,1\}$) are well-defined, and the broken graph norm~\eqref{eq:broken_graph} extends to a seminorm $|\cdot|_H$ in $V(H)$ by the same formula. Indeed, it is of the form~\eqref{eq:H}, with maps $z\mapsto z|_K$, $z\mapsto z'|_K$ and $z\mapsto z''|_K$ onto $L^q(K)$ (for $K\in\CT_H$), and $z\mapsto h_{x_i}^{(1-q)/q}\jmp{z'}_{x_i}$ for $x_i\in\CF_H$ (counting measure), each with values in $\mathbb R$. Since $V\subset C^1[0,1]$
(by the Sobolev embedding $W^{2,q}(0,1)\hookrightarrow C^1[0,1]$) and elements of $V$ satisfy
the homogeneous Neumann condition, every jump nodal term vanishes at $v\in V$, so $|v|_H=\|v\|_V$. Hence Hypothesis~\ref{ass:norms} holds, with $c_1=c_2=1$, and we endow $V(H)$ with the norm~\eqref{eq:sum-norm}.
 
\begin{proposition}\label{prop:assump-norm_one-dim}
The above defined norms $\|\cdot\|_V$, $\|\cdot\|_{V_H}$, and $\|\cdot\|_{V(H)}$ satisfy Assumption~\ref{ass:extended_norm},
with mesh-independent constants.
\end{proposition}
 
\begin{proof}
Hypothesis~\ref{ass:norms} holds, so Proposition~\ref{prop:sum-norm-assumption} applies.
\end{proof}
 
Next, we verify the Fortin Assumption~\ref{ass:Fortin}.

\begin{proposition}\label{prop:Fortin-1d}
$V_H$ and $G_H\eq\spn\{\mathbbm{1}_K\}_{K\in\CT_H}$ satisfy Assumption~\ref{ass:Fortin}. That is, there exists a Fortin operator
$\Pi:V\to V_H$ verifying \eqref{Fortin1} and \eqref{Fortin2}, with a mesh-independent constant $C_\Pi>0$, and such that $\Pi w_H=w_H$ for all $w_H\in V\cap V_H$.
\end{proposition}

\begin{proof}
Let $L_H:C[0,1]\to\mathbb{P}_1(\CT_H)$ be the standard nodal linear interpolant,
well-defined on $V$ since $V\subset C^1[0,1]$. On each element $K=[x_{i-1},x_i]$ of
diameter $h_K$, the affine change of variables to the reference interval together with the
Bramble--Hilbert lemma (see~\cite[Lemma 13.8]{ern_guermond_2021a}) gives, for $v \in W^{2,q}(K)$,
\begin{equation}\label{eq:1d-interp}
  \|v-L_Hv\|_{q,K} \lesssim h_K^2\|v''\|_{q,K} \qquad\hbox{ and }\qquad
  \|(v-L_Hv)'\|_{q,K} \lesssim h_K\|v''\|_{q,K}. 
\end{equation}
Similarly, since each $b_K$ is the fixed quadratic bubble on the reference interval composed
with the affine map to $K$, their local norms scale as 
\begin{equation}\label{eq:b_K_estimates}
\|b_K\|_{q,K}\lesssim h_K^{1/q},\qquad \|b_K'\|_{q,K}\lesssim h_K^{1/q-1}\qquad \hbox{and}\qquad\|b_K''\|_{q,K}\lesssim h_K^{1/q-2}, 
\end{equation}
with mesh-independent implicit constants.

Define $\Pi v := L_Hv + \sum_{K\in\CT_H}\beta_Kb_K$. Since $L_Hv\in\mathbb{P}_1(\CT_H)$
and $b_K\in\CB(\CT_H)$ for every $K$, then $\Pi v\in V_H$.
We choose $\beta_K$ so that
$\int_K\Pi v=\int_Kv$ for every $K$, as in Proposition~\ref{Fortin_P0CR}. Since $\int_Kb_K=c\,|K|$ for a
mesh-independent constant $c$, Hölder's inequality and~\eqref{eq:1d-interp} give
\begin{equation}\label{eq:beta_estimates}
 \beta_K = \Big(\int_Kb_K\Big)^{-1}\int_K(v-L_Hv) \qquad
 \hbox{ and }\qquad |\beta_K| \lesssim h_K^{2-1/q}\|v''\|_{q,K}.    
\end{equation}
Combining~\eqref{eq:1d-interp} with~\eqref{eq:b_K_estimates} and~\eqref{eq:beta_estimates}, on each element $K$ we have
\begin{equation}\label{eq:1d-Pi-err}
 \|v-\Pi v\|_{q,K} + h_K\|(v-\Pi v)'\|_{q,K}+h_K^2\|(v-\Pi v)''\|_{q,K}\lesssim h_K^2\|v''\|_{q,K}.
\end{equation}
Thus, using triangle inequalities and the fact that $h_K\le 1$, we can show that the elementwise terms of $\|\Pi v\|_{V_H}$ satisfy
$$
  \|\Pi v\|_{q,K}^q+\|(\Pi v)'\|_{q,K}^q+\|(\Pi v)''\|_{q,K}^q\lesssim\|v\|_{W^{2,q}(K)}^q.
$$

At an interior node $x_i$ shared by $K_i$ and $K_{i+1}$, we have $\jmp{v'}_{x_i}=0$ (since $v\in C^1[0,1]$), so that $\jmp{(\Pi v)'}_{x_i}=\jmp{(\Pi v-v)'}_{x_i}$. 
The trace inequality $|\phi(x)|^q\lesssim h_K^{-1}\|\phi\|_{q,K}^q+h_K^{q-1}\|\phi'\|_{q,K}^q$, for $\phi\in W^{1,q}(K)$ and $x$ an endpoint of $K$, applied to $(\Pi v-v)'|_K$ for $K\in\{K_i,K_{i+1}\}$, together with~\eqref{eq:1d-Pi-err} and the fact that $h_{K_i}+h_{K_{i+1}} = h_{x_i}$, gives
$$
h_{x_i}^{1-q}|\jmp{(\Pi v)'}_{x_i}|^q\lesssim\|v''\|_{q,K_i}^q+\|v''\|_{q,K_{i+1}}^q,
$$
and the same argument applies at the boundary nodes, since $v'(0)=v'(1)=0$.


Summing over all elements and nodes yields $\|\Pi v\|_{V_H}^q\lesssim\|v\|_V^q$, which implies~\eqref{Fortin1} by Lemma~\ref{lem:sum-norm-Fortin}; while property~\eqref{Fortin2} holds by the choice of $\beta_K$. 

If $w_H=p_H+\sum_K\gamma_Kb_K\in V\cap V_H$ with $p_H\in\mathbb P_1(\CT_H)$, then $L_Hw_H=p_H$ (since the bubbles vanish at the nodes). Hence, $\beta_K=\gamma_K$ and $\Pi w_H=w_H$. 

\end{proof}

Finally, Assumption~\ref{ass:extended} was already verified in Section~\ref{sec:one-dim} for the operator $\CO_H:V_H\to V$ defined in~\eqref{eq:Hermite_OH}.

\subsection{Two-dimensional anisotropic graph-space projection (Section~\ref{sec:dipole})}\label{app:graph-2d}

Consider the setting of Section~\ref{sec:dipole}: $\Omega$ is a rectangle with sides parallel to the coordinate axes, $\sigma=\operatorname{diag}(\sigma_1,\sigma_2)$ with $\sigma_1,\sigma_2>0$, and $q>2$. We consider the space $V$ of~\eqref{eq:trial-test}, which, since $\sigma$ is symmetric, reads
$$
  V=\big\{v\in W^{1,q}(\Omega):\ \operatorname{div}(\sigma\nabla v)\in L^q(\Omega),\ (\sigma\nabla v)\cdot\bn=0\big\}.
$$
This space is endowed with the graph norm $\|\cdot\|_V$ of Section~\ref{sec:diracdeltaderivative} and its nonconforming discretization $V_H=\mathbb P_1(\CT_H)+\CB(\CT_H)$ is endowed with the broken graph norm $\|\cdot\|_{V_H}$ of Section~\ref{sec:dipole}. As usual, our trial space will be $G_H\eq\spn\{\mathbbm{1}_K\}_{K\in\CT_H}$. 

The change of variables $y_k=x_k/\sqrt{\sigma_k}$ (with $k=1,2$) maps $\Omega$ onto a rectangle, $\operatorname{div}(\sigma\nabla v)$ onto the Laplacian, and the condition $(\sigma\nabla v)\cdot\bn=0$ onto a homogeneous Neumann condition. Since the interior angles of a rectangle are equal to $\pi/2$, the singular exponents of the Neumann problem at the corners are even integers, so that no singular function appears, and the solutions of the Neumann problem for the Laplacian with right-hand side in $L^q(\Omega)$ belong to $W^{2,q}(\Omega)$, with $\|w\|_{W^{2,q}(\Omega)}\lesssim\|\Delta w\|_{L^q(\Omega)}+\|w\|_{W^{1,q}(\Omega)}$~\cite[Lemma~4.4.3.1, Theorems~4.3.2.4 and~4.4.3.7]{grisvard_1985}.

Hence $V\subset W^{2,q}(\Omega)$ and
\begin{equation}\label{eq:reg-2d}
  \|v\|_{W^{2,q}(\Omega)}\lesssim\|v\|_V,\qquad\forall\,v\in V.
\end{equation}

In particular, since $q>2$, we have $V\subset C^1(\overline\Omega)$, and the functional $f=-\operatorname{div}(\boldsymbol\beta\delta_{x_0})$ of Section~\ref{sec:diracdeltaderivative} belongs to $V^*$.
 
For $z\in V(H)$ and $K\in\CT_H$ we have $z|_K\in W^{2,q}(K)$, since $V\subset W^{2,q}(\Omega)$ and $V_H$ consists of piecewise polynomials. Thus, the jumps $\jmp{(\sigma\nabla z)\cdot\bn_F}_F\in L^q(F)$ are well-defined (for each $F\in\mathcal F_H$) and the broken graph norm $\|\cdot\|_{V_H}$ extends to a seminorm $|\cdot|_H$ in $V(H)$ by the same formula. Such seminorm is of the form~\eqref{eq:H}, with maps $z\mapsto z|_K$, $z\mapsto\nabla z|_K$ and $z\mapsto\operatorname{div}(\sigma\nabla z|_K)$ onto $L^q(K)$ (for $K\in\CT_H$), and $z\mapsto h_F^{(1-q)/q}\jmp{(\sigma\nabla z)\cdot\bn_F}_F\in L^q(F)$ (for $F\in\mathcal F_H$). 

Let $v\in V$. Since $\nabla v\in [W^{1,q}(\Omega)]^2$, the traces of $\sigma\nabla v$ from both sides of an interior facet coincide, and, by Green's formula, the weak Neumann condition in~\eqref{eq:trial-test} gives $(\sigma\nabla v)\cdot\bn=0$ on $\partial\Omega$. Thus, every facet term of $|\cdot|_H$ vanishes at $v$, and $|v|_H=\|v\|_V$. Hence, Hypothesis~\ref{ass:norms} holds with $c_1=c_2=1$, and we endow $V(H)$ with the norm~\eqref{eq:sum-norm}.

\begin{proposition}\label{prop:assump-norm_2d}
The above-defined norms $\|\cdot\|_V$, $\|\cdot\|_{V_H}$, and $\|\cdot\|_{V(H)}$ satisfy Assumption~\ref{ass:extended_norm}, with mesh-independent constants.
\end{proposition}
 
\begin{proof}
Hypothesis~\ref{ass:norms} holds, so Proposition~\ref{prop:sum-norm-assumption} applies.
\end{proof}

Next, we verify the Fortin Assumption~\ref{ass:Fortin}.
 
\begin{proposition}\label{prop:Fortin-2d}
The discrete spaces $V_H$ and $G_H$ satisfy Assumption~\ref{ass:Fortin}. That is, there exists a Fortin operator $\Pi:V\to V_H$ verifying \eqref{Fortin1} and \eqref{Fortin2}, with a mesh-independent constant $C_\Pi>0$, and such that $\Pi w_H=w_H$ for all $w_H\in V\cap V_H$.
\end{proposition}
 
\begin{proof}
Let $L_H:C(\overline\Omega)\to\mathbb P_1(\CT_H)$ be the standard nodal linear interpolant, well defined on $V$ since $V\subset C^1(\overline\Omega)$. On each element $K$ of diameter $h_K$, the affine change of variables to the reference element, together with the Bramble--Hilbert lemma (see~\cite[Lemma 13.8]{ern_guermond_2021a}), gives 
\begin{equation}\label{eq:2d-interp}
  \|v-L_Hv\|_{q,K}\lesssim h_K^2\|D^2v\|_{q,K}\quad\hbox{and}\quad
  \|\nabla(v-L_Hv)\|_{q,K}\lesssim h_K\|D^2v\|_{q,K},\qquad \forall 
  v\in W^{2,q}(K),
\end{equation}
where $D^2v$ denotes the Hessian of $v$. Similarly, since $b_K$ is the fixed cubic bubble on the reference triangle composed with the affine map to $K$, we have 
\begin{equation}\label{eq:b_K_2d}
\|b_K\|_{q,K}\lesssim|K|^{1/q},\quad \|\nabla b_K\|_{q,K}\lesssim h_K^{-1}|K|^{1/q}\quad \hbox{and}\quad \|D^2b_K\|_{q,K}\lesssim h_K^{-2}|K|^{1/q},
\end{equation} 
with mesh-independent implicit constants.
 
Define $\Pi v:=L_Hv+\sum_{K\in\CT_H}\beta_Kb_K\in V_H$, where we choose $\beta_K$ so that $\int_K\Pi v=\int_Kv$ for every $K$, as in Proposition~\ref{Fortin_P0CR}. Since $\int_Kb_K=|K|/60$, Hölder's inequality and~\eqref{eq:2d-interp} give
\begin{equation}\label{eq:beta_K}
  \beta_K=\Big(\int_Kb_K\Big)^{-1}\int_K(v-L_Hv)\qquad\hbox{and}
  \qquad
  |\beta_K|\lesssim|K|^{-1/q}h_K^2\|D^2v\|_{q,K}.
\end{equation}
Combining~\eqref{eq:2d-interp} with~\eqref{eq:b_K_2d} and~\eqref{eq:beta_K}, yields
\begin{equation}\label{eq:2d-Pi-err}
  \|v-\Pi v\|_{q,K}+h_K\|\nabla(v-\Pi v)\|_{q,K}+h_K^2\|D^2(v-\Pi v)\|_{q,K}\lesssim h_K^2\|D^2v\|_{q,K}.
\end{equation}
Thus, using triangle inequalities, the fact that  $h_K\le\operatorname{diam}(\Omega)$, and the bound $|\operatorname{div}(\sigma\nabla(\cdot))|\lesssim|D^2(\cdot)|$, we can show that the elementwise terms of $\|\Pi v\|_{V_H}$ satisfy
$$
  \|\Pi v\|_{q,K}^q+\|\nabla\Pi v\|_{q,K}^q+\|\operatorname{div}(\sigma\nabla\Pi v)\|_{q,K}^q\lesssim\|v\|_{W^{2,q}(K)}^q .
$$
 
For the facet terms, we have seen that $\jmp{(\sigma\nabla v)\cdot\bn_F}_F=0$, so that 
$$
\jmp{(\sigma\nabla\Pi v)\cdot\bn_F}_F = \jmp{(\sigma\nabla(\Pi v-v))\cdot\bn_F}_F,\quad \forall F\in\mathcal F_H.
$$ 
The trace inequality $\|\phi\|_{q,F}^q\lesssim h_K^{-1}\|\phi\|_{q,K}^q+h_K^{q-1}\|\nabla\phi\|_{q,K}^q$, for $\phi\in W^{1,q}(K)$ and $F\in\mathcal F_K$, applied to the components of $\sigma\nabla(\Pi v-v)|_K$, together with~\eqref{eq:2d-Pi-err} and the fact that $h_F\simeq h_K$, gives
$$
  h_F^{1-q}\big\|\jmp{(\sigma\nabla\Pi v)\cdot\bn_F}_F\big\|_{q,F}^q\lesssim\sum_{K\in\CT_H:\,F\in\mathcal F_K}\|D^2v\|_{q,K}^q .
$$
 
Summing over all elements and facets, and using~\eqref{eq:reg-2d}, yields $\|\Pi v\|_{V_H}^q\lesssim\|v\|_{W^{2,q}(\Omega)}^q\lesssim\|v\|_V^q$, which implies~\eqref{Fortin1} by Lemma~\ref{lem:sum-norm-Fortin}; while property~\eqref{Fortin2} holds by the choice of $\beta_K$. 

If $w_H=p_H+\sum_K\gamma_Kb_K\in V\cap V_H$ with $p_H\in\mathbb P_1(\CT_H)$, then $L_Hw_H=p_H$, since the bubbles vanish at the vertices. Hence, $\beta_K=\gamma_K$ and $\Pi w_H=w_H$.
\end{proof}

Finally, we verify Assumption~\ref{ass:extended}. 

Consider the Hsieh--Clough--Tocher space $W_H\subset C^1(\overline\Omega)$, which consists of piecewise polynomial functions in $C^1(\overline\Omega)$, that are cubic on each of the three triangles obtained by joining the barycenter of every $K\in\CT_H$ to its vertices~\cite[Section~6.1]{ciarlet_2002}. The degrees of freedom $\{N_i\}$ of $W_H$ are: $v\mapsto v(a)$, $v\mapsto\partial_1v(a)$ and $v\mapsto\partial_2v(a)$, for every vertex $a$ of $\CT_H$; and $v\mapsto(\nabla v\cdot\bn_F)(m_F)$ for every $F\in\mathcal F_H$, where $m_F$ is the midpoint of $F$ and $\bn_F$ its normal.  For every $K\in\CT_H$, the twelve degrees of freedom associated with the vertices and facets of $K$ determine the elements of $W_H|_K$, while $\mathbb P_3(K)\subset W_H|_K$~\cite[Section~6.1]{ciarlet_2002}. We call $x_i$ the node (a vertex or a facet midpoint) at which $N_i$ is evaluated, denote by $\{\phi_i\}$ the basis of $W_H$ dual to $\{N_i\}$, and let $I^\partial$ be the set of indices $i$ such that $x_i\in\partial\Omega$ and $N_i$ is a derivative in the direction normal to a side of $\Omega$ containing $x_i$, which encode the Neumann condition. With $\omega_i:=\{K\in\CT_H:x_i\in\overline K\}$ as in~\eqref{eq:Oswald} and weights $\mu_{i,K}\ge0$ such that $\sum_{K\in\omega_i}\mu_{i,K}=1$ (for instance, $\mu_{i,K}=1/\#\omega_i$ as in~\eqref{eq:Oswald}), we define
\begin{equation}\label{eq:Oswald-2d}
\CO_H(v_H):=\sum_{i}\alpha_i(v_H)\,\phi_i,
\qquad\text{where}\quad
\alpha_i(v_H):=
\begin{cases}
\displaystyle\sum_{K\in\omega_i}\mu_{i,K}\,N_i\big(v_H|_K\big), & i\notin I^\partial, \\[10pt]
0, & i\in I^\partial.
\end{cases}
\end{equation}
Since $v_H$ is continuous, $\alpha_i(v_H)=v_H(x_i)$ for the point values, so the averaging only acts on the derivatives.

\begin{proposition}\label{prop:Oswald-2d}
For any choice of the weights, the operator $\CO_H:V_H\to V$ defined by~\eqref{eq:Oswald-2d} satisfies Assumption~\ref{ass:extended}. Moreover, for $f=-\operatorname{div}(\boldsymbol\beta\delta_{x_0})$, let $K_0\in\CT_H$ be such that $x_0$ lies in the interior of $K_0$ and $\overline{K_0}\cap\partial\Omega=\emptyset$, and let $\mu_{i,K_0}=1$ whenever $x_i\in\overline{K_0}$. Then $\langle f,\CO_Hv_H\rangle_{V^*,V}=\boldsymbol\beta\cdot\nabla(v_H|_{K_0})(x_0)$ for all $v_H\in V_H$, which is the right-hand side used in Section~\ref{sec:dipole}.
\end{proposition}
 
\begin{proof}
The operator is linear. Let $v:=\CO_Hv_H\in W_H$. Since $v\in C^1(\overline\Omega)$ is piecewise cubic, $\nabla v$ is Lipschitz continuous, so $v\in W^{2,q}(\Omega)$ and $\operatorname{div}(\sigma\nabla v)\in L^q(\Omega)$. Let $F\in\mathcal F_H^\partial$, and let $\pm e_k$ be the outward normal of the side of $\Omega$ containing $F$. Since $v$ is cubic on the triangle of the subdivision that has $F$ as a side, $\nabla v\cdot\bn$ is a quadratic polynomial on $F$. Its values at $m_F$ and at the endpoints of $F$ are, up to sign, the coefficients $\alpha_i(v_H)$ of the degrees of freedom $(\nabla v\cdot\bn_F)(m_F)$ and $\partial_kv$ at these endpoints, which are indexed by $I^\partial$, so they vanish, and so does $\nabla v\cdot\bn$ on $F$. Thus $(\sigma\nabla v)\cdot\bn=\sigma_k\nabla v\cdot\bn=0$ on $\partial\Omega$, and Green's formula gives the weak Neumann condition in~\eqref{eq:trial-test}. Hence $v\in V$.
 
Let $w_H\in V_H\cap V$. Since $V\subset C^1(\overline\Omega)$, $N_i(w_H|_K)=N_i(w_H)$ for every $K\in\omega_i$, so $\alpha_i(w_H)=N_i(w_H)$ for $i\notin I^\partial$; this also holds for $i\in I^\partial$, since $N_i(w_H)=0$: indeed, $(\sigma\nabla w_H)\cdot\bn=0$ on $\partial\Omega$ and $\sigma$ is diagonal, so the continuous function $\nabla w_H\cdot\bn$ vanishes on every side of $\Omega$. On each element, $w_H$ is cubic, so $w_H\in W_H$ and $\CO_Hw_H=\sum_iN_i(w_H)\,\phi_i=w_H$.
 
Finally, since $\overline{K_0}\cap\partial\Omega=\emptyset$, no $i$ with $x_i\in\overline{K_0}$ belongs to $I^\partial$, so $N_i(\CO_Hv_H)=\alpha_i(v_H)=N_i(v_H|_{K_0})$ for these twelve degrees of freedom. Since $v_H|_{K_0}\in\mathbb P_3(K_0)\subset W_H|_{K_0}$ and these degrees of freedom determine the elements of $W_H|_{K_0}$, it follows that $\CO_Hv_H=v_H|_{K_0}$ on $K_0$. For $v\in V$ we have $\langle f,v\rangle_{V^*,V}=(\boldsymbol\beta\cdot\nabla v)(x_0)$, so $\langle f,\CO_Hv_H\rangle_{V^*,V}=\boldsymbol\beta\cdot\nabla(v_H|_{K_0})(x_0)$.
\end{proof}

\bibliographystyle{acm}
\bibliography{mybibfile}

\end{document}